\documentclass[12pt]{article}
\emergencystretch 3em  \usepackage{fullpage,graphicx,amsmath,amsfonts,verbatim}
\usepackage[small,bf]{caption}
\usepackage{amssymb,amsthm,mathtools}
\usepackage{booktabs,array}
\usepackage{nicematrix}
\usepackage{needspace,placeins}
\usepackage[dvipsnames]{xcolor}
\usepackage{tikz}
\usetikzlibrary{arrows.meta}
\usepackage[numbers]{natbib}
\usepackage{algorithm,algpseudocode}
\usepackage[hidelinks]{hyperref}
\usepackage[nameinlink,noabbrev,capitalize]{cleveref}
\usepackage{xspace}

\newcommand{\reals}{{\bf R}}

\newcommand{\symm}{{\bf S}}

\newcommand{\conv}{\mathop{\bf conv}}

 \DeclareMathOperator{\dist}{dist}
\newcommand{\argmin}{\mathop{\rm argmin}}

\newcommand{\ie}{{\it i.e.}}

\newcommand{\R}{\reals}
\newcommand{\E}{\mathcal{E}}   \newcommand{\F}{\mathcal F}    \newcommand{\ip}[2]{\langle #1,#2\rangle}
\newcommand{\norm}[1]{\lVert #1\rVert}
\newcommand{\spanop}{\mathop{\bf span}}
\newcommand{\tr}{\operatorname{tr}}

\newcommand{\certgap}{\mathcal G}  \newcommand{\idxset}{\mathcal I}   \newcommand{\islack}{\mathcal Q}   \newcommand{\effw}{{\tilde w_x}}   \newcommand{\YW}{Y^{W}}   \newcommand{\GW}{G^{W}}
\newcommand{\FW}{F^{W}}

\xspaceaddexceptions{$}  \DeclareRobustCommand{\methodname}[1]{\ifmmode\text{\upshape\sffamily #1}\else\mbox{\sffamily #1}\fi}
\newcommand{\OGM}{{\methodname{OGM}}\xspace}
\newcommand{\OGMG}{{\methodname{OGM-G}}\xspace}
\newcommand{\ITEM}{{\methodname{ITEM}}\xspace}
\newcommand{\ITEMf}{{\methodname{ITEM-f}}\xspace}
\newcommand{\ITEMx}{{\methodname{ITEM-x}}\xspace}
\newcommand{\ITEMwf}{{\methodname{ITEM-wf}}\xspace}
\newcommand{\ITEMGD}{{\methodname{ITEM-GD}}\xspace}
\newcommand{\TMMGD}{{\methodname{TMM-GD}}\xspace}
\newcommand{\ITEMGG}{{\methodname{ITEM-GG}}\xspace}

\makeatletter
\renewcommand*{\theHALG@line}{\thealgorithm.\arabic{ALG@line}}
\crefalias{ALG@line}{line}
\AddToHook{env/algorithmic/begin}{\def\@currentcounter{ALG@line}}
\renewcommand{\paragraph}{\@startsection{paragraph}{4}{\z@}{-3.25ex \@plus -1ex \@minus -.2ex}{-1em}{\normalfont\normalsize\bfseries}}
\makeatother

\newtheorem{theorem}{Theorem}
\newcommand{\newsharedtheorem}[2]{\newtheorem{#1}[theorem]{#2}\AddToHook{env/#1/begin}{\crefalias{theorem}{#1}}}
\newsharedtheorem{lemma}{Lemma}
\newsharedtheorem{proposition}{Proposition}
\newsharedtheorem{corollary}{Corollary}
\theoremstyle{remark}
\newsharedtheorem{remark}{Remark}
\newtheorem*{example}{Example}
\theoremstyle{definition}
\newsharedtheorem{definition}{Definition}
\newsharedtheorem{assumption}{Assumption}
\crefname{assumption}{Assumption}{Assumptions}

\newif\ifshowrev

 \allowdisplaybreaks[1]

\title{\ITEMx: Uniquely Optimal Acceleration via Sharp Zero-Chains}
\author{
  SangYeop Woo\thanks{Both authors contributed equally.}\\ Seoul National University
  \and Jisun Park\footnotemark[1]\\ Princeton University
}
\date{\today}

\begin{document}
\maketitle

\begin{abstract}
  We introduce \ITEMx, a family of anytime-optimal fixed-step first-order methods for the final squared distance to a minimizer.
  We construct sharp zero-chains and show that no fixed-step or adaptive gradient-span method improves on the guarantee of \ITEMx.
  This exact optimality result holds for $L$-smooth $\mu$-strongly convex minimization problems with $0 < \mu < L$,
  given a nonzero initial condition which is a nonnegative weighting of the initial squared distance, function-value gap, and squared gradient norm.
  We further prove that \ITEMx and Drori's \ITEMwf are uniquely optimal among fixed-step methods for the final squared distance and the final function-value gap, respectively.
  The uniqueness further extends to $\mu=0$ for the final function-value gap whenever the weight on the initial squared distance is positive.
  The proofs of unique optimality share a common argument:
  fix a sharp zero-chain independent of the method.
  The resulting lower bound equals the minimax value for each criterion,
  so every optimal fixed-step method attains this bound with equality on this instance.
  Combining this equality with a dual certificate obtained from exact interpolation determines every coefficient of the method.
\end{abstract}

\section{Introduction}
\label{sec:introduction}
Accelerated first-order methods \citep{nesterovMethodSolvingConvex1983,nesterovSmoothMinimizationNonsmooth2005,beckFastIterativeShrinkageThresholding2009,vanscoyFastestKnownGlobally2018} attain the optimal dependence on the iteration budget for many classes of smooth convex problems; see, for example, \citet{nesterovLecturesConvexOptimization2018}.
Such an optimality statement is meaningful only after fixing the function class, initial condition, and final performance measure.
Consider a single gradient step on an $L$-smooth, $\mu$-strongly convex function with $0<\mu<L$.
The optimal step size in dimension $d\ge2$ for the final squared distance is $2/(L+\mu)$ with a bound on the initial squared distance~\citep{taylorOptimalGradientMethod2023}, whereas it is $1/\sqrt{L\mu}$ with a bound on the initial function-value gap (\cref{thm:itemx-optimal,thm:main}).
Even with the criterion fixed, several methods can be simultaneously optimal.
For instance, when $\mu=0$, gradient descent with any constant step size in $(0,2/L)$ attains the best final squared distance under a bound on the initial squared distance (\cref{cv:prop:five}).

This distinction raises a structural question:
when does exact minimax optimality uniquely determine the coefficients of a fixed-step first-order method?
In this paper, we answer this question for the final squared distance and the final function-value gap, measuring the quality of the starting point by a weighted combination of its squared distance to the minimizer, function-value gap, and squared gradient norm.
Unlike the example above, for $0<\mu<L$ and every such weighting, exact minimax optimality determines a unique fixed-step method for each criterion: \ITEMx, a new family of optimal methods that we construct, for the final squared distance, and Drori's \ITEMwf for the final function-value gap.
Our contributions are summarized as follows.
\begin{itemize}
\item
  \textbf{Anytime optimality under weighted initial conditions.}
  For $0<\mu<L$ and every nonzero, nonnegative weight vector~$w = (w_x,w_f,w_g)$,
  a single run of \ITEMx$(w)$ can stop after any $k\in\{1,\ldots,N\}$ gradient calls and return an output that attains the $k$-call minimax value.
A Lyapunov upper bound and a matching lower bound establish this exact optimality over all gradient-span methods when $d\ge N+1$ and over all deterministic methods when $d \ge 2N+1$.
  This extends the anytime optimality of \ITEM and \TMMGD from their pure initial conditions.
  In particular, \ITEMx$(0,1,0)$ is the first known method to attain the minimax value for the final squared distance to a minimizer under a bound on the initial function-value gap alone.

\item
  \textbf{Uniqueness of the optimal methods.}
  For $0<\mu<L$ and every nonzero, nonnegative weight vector,
  \ITEMx is the unique optimal fixed-step method for the final squared distance when $d\ge N+1$, and Drori's \ITEMwf \citep{droriExactOracleComplexity2026} is uniquely optimal for the final function-value gap when $d\ge N+2$.
  The result for \ITEMwf extends to $\mu=0$ when the initial squared distance has positive weight, whereas each remaining criterion at $\mu=0$ has either infinitely many optimal fixed-step methods or a fixed-step minimax value of $+\infty$.

\item
  \textbf{From sharp zero-chains to unique optimality.}
  We construct hard instances, called \emph{sharp zero-chains}, on which the zero-chain property~\citep{carmonLowerBoundsFinding2020} gives a lower bound over all gradient-span methods that matches the guarantee of \ITEMx or \ITEMwf.
  For the function-value criteria, our construction recovers Drori's hard instances~\citep{droriExactOracleComplexity2026}.
  Because each instance does not depend on the method, every optimal fixed-step method attains this bound with equality on it.
  Complementary slackness with the method's dual certificate from exact interpolation determines all its step sizes.
\end{itemize}

\subsection{Problem setting}
\label{sec:setting}
Consider the unconstrained minimization problem
\begin{equation*}
  \begin{array}{ll}
    \textnormal{minimize} & f(x),
  \end{array}
\end{equation*}
where $x\in\R^d$ is the optimization variable and~$f \colon \reals^d \to \reals$ is the objective function belonging to the class~$\F_{\mu,L}(\R^d)$ of $L$-smooth $\mu$-strongly convex functions with $0\le\mu<L$.
For $\mu=0$, $\F_{0,L}(\R^d)$ is the class of $L$-smooth convex functions.
We assume that $f$ has a minimizer~$x_\star$, as it always does when $\mu>0$, and write $f_\star=f(x_\star)$ and $g_\star=\nabla f(x_\star)=0$.

\paragraph{First-order methods.}
We consider first-order methods that start from~$x_0$, query the first-order oracle~$x\mapsto(f(x),\nabla f(x))$ at $x_0,\ldots,x_{N-1}$, and output~$x_N$,
given the iteration budget~$N$.
Such a method is \emph{deterministic} if each query and the output depend only on $x_0$ and the function values and gradients observed so far.
A deterministic method is a \emph{gradient-span method} if its iterates move from~$x_0$ only along these gradients, \ie, $x_i\in x_0+\spanop\{\nabla f(x_0),\ldots,\nabla f(x_{i-1})\}$ for $1\le i\le N$.
Write $\mathcal M$ for the class of these gradient-span methods.
A method $M \in \mathcal M$ then maps an instance $(f, x_0)$ to the output $x_N$.
If a strictly lower triangular matrix $C \in \R^{(N+1)\times(N+1)}$ gives its iterates by
\begin{equation}\label{eq:method}
  x_i = x_0 - \frac{1}{L} \sum_{j=0}^{i-1} C_{i,j} \nabla f(x_j)
  \qquad (1 \le i \le N)
\end{equation}
on every instance $(f,x_0)$,
this method is a \emph{fixed-step} method.
Here, $C$ is called the \emph{cumulative array}, since its $i$-th row collects the total coefficients of the past gradients in $x_i - x_0$.
We write $M_C$ for the fixed-step method given by $C$ and identify it with its cumulative array.
We write $\mathcal M_{\mathrm{fix}}\subseteq\mathcal M$ for the class of fixed-step methods and refer to the remaining methods in~$\mathcal M$ as \emph{adaptive} methods.

\paragraph{Worst-case performance.}
Given an initial quantity and a final performance measure, the \emph{worst-case criterion} is the supremum of the ratio of the performance measure to the quality of the initial point over the function class.
Write $f_i = f(x_i)$ and $g_i = \nabla f(x_i)$ at each iterate~$x_i$.
We measure the quality of the initial point following the convention of~\citet{droriExactOracleComplexity2026}.
For a nonzero weight $w = (w_x, w_f, w_g)\ge 0$, let
\begin{equation}\label{eq:weighted-initial}
 D_w = w_x\norm{x_0-x_\star}^2+\frac{2w_f}{L}(f_0-f_\star)+\frac{w_g}{L^2}\norm{g_0}^2.
\end{equation}
We define the \emph{distance criteria}~$\E^x_w$ and the \emph{function-value criteria}~$\E_w^f$ by
\begin{align*}
  \E^x_w(M) &=
    \sup \left\{
      \frac{\norm{x_N-x_\star}^2}{D_w}\ \middle|\
      f\in\F_{\mu,L}(\R^d),\ x_0\in\R^d,\ x_\star\in\argmin f,\ D_w>0
    \right\},\\
  \E_w^f(M) &=
    \sup \left\{
      \frac{f_N-f_\star}{D_w}\ \middle|\
      f\in\F_{\mu,L}(\R^d),\ x_0\in\R^d,\ x_\star\in\argmin f,\ D_w>0
    \right\}.
\end{align*}
For $0<\mu<L$, the condition $D_w>0$ is equivalent to $x_0\ne x_\star$.
For a fixed-step method $M_C$, we write $\E(C)$ for $\E(M_C)$.
The subscript and superscript of~$\E$ indicate the initial quantity in the denominator and the final performance measure in the numerator, respectively.
Here $x$ stands for the distance to a minimizer,
$f$ for the function-value gap,
and $g$ for the gradient norm.
In particular, for~$\mathsf m\in\{x,f\}$,
\begin{equation*}
 \E_x^{\mathsf m}=\E_{(1,0,0)}^{\mathsf m},\qquad
 \E_f^{\mathsf m}=\E_{(0,L/2,0)}^{\mathsf m},\qquad
 \E_g^{\mathsf m}=\E_{(0,0,L^2)}^{\mathsf m},
\end{equation*}
denote the \emph{pure criteria} whose denominators are exactly $\norm{x_0-x_\star}^2$, $f_0-f_\star$, and $\norm{g_0}^2$.
Since $D_{cw}=cD_w$, we have $\E_{cw}^{\mathsf m}=\E_w^{\mathsf m}/c$ for every $c>0$, so scaling~$w$ does not change which methods are optimal, and we also refer to $\E_f^{\mathsf m}$ and $\E_g^{\mathsf m}$ by the weights $(0,1,0)$ and $(0,0,1)$.

\paragraph{Minimax optimality and uniqueness.}
The \emph{fixed-step minimax value} of a criterion~$\E$ is $\tau=\inf_{M\in\mathcal M_{\mathrm{fix}}}\E(M)$.
For the weighted criteria, we write
\begin{equation*}
 \tau_w^x=\inf_{M\in\mathcal M_{\mathrm{fix}}}\E_w^x(M),\qquad
 \tau_w^f=\inf_{M\in\mathcal M_{\mathrm{fix}}}\E_w^f(M).
\end{equation*}
A method is \emph{optimal} over a class if it attains the infimum of the criterion over that class, such as~$\mathcal M_{\mathrm{fix}}$.
It is \emph{exactly optimal} if it is optimal over~$\mathcal M$, that is, its worst-case value itself, not only its rate in~$N$, is the smallest among all fixed-step and adaptive gradient-span methods.
A fixed-step method is \emph{uniquely optimal} if it is the unique minimizer of the criterion over $\mathcal M_{\mathrm{fix}}$.

\begin{example}[\OGM]
For every $f\in\F_{0,L}(\R^d)$, the Optimized Gradient Method (\OGM) guarantees $f_N-f_\star\le L\norm{x_0-x_\star}^2/(2\theta_N^2)$ after $N$ gradient queries \citep{kimOptimizedFirstorderMethods2016}, where $\theta_N$ grows linearly with~$N$.
Thus $\E_x^f(\OGM)\le L/(2\theta_N^2)$ when $\mu=0$.
When $d\ge N+1$, this bound matches the lower bound of \citet{droriExactInformationbasedComplexity2017} over~$\mathcal M$, so \OGM is exactly optimal and $\tau_x^f=L/(2\theta_N^2)$.
\citet[Theorem~1.1]{grimmerMinimaxOptimalityUniqueness2026} showed that \OGM is moreover uniquely optimal when $d\ge N+2$.
\end{example}

\subsection{Related work}

\Cref{tab:criterion-map} below compares our results with known results.

\begin{table}[ht]
  \centering
  \caption{Minimax optimality under weighted initial conditions.
Exact optimality is over all gradient-span methods and holds when $d\ge N+1$; uniqueness is among fixed-step methods and holds when $d\ge N+1$ for the final squared distance and when $d\ge N+2$ for the final function-value gap.
    The marks $\checkmark$, $(\checkmark)$, and $\times$ indicate new results, results reproved here, and nonuniqueness of optimal fixed-step methods, respectively.
    A dash (-) denotes a previously unnamed method.}
  \label{tab:criterion-map}

  \footnotesize
  \definecolor{distancebody}{HTML}{C8DDE9}
  \definecolor{distancehead}{HTML}{285A78}
  \definecolor{gaphead}{HTML}{F2F2F2}
  \renewcommand{\arraystretch}{1.36}
  \setlength{\tabcolsep}{3.5pt}
  \begin{NiceTabularX}{\linewidth}{w{c}{64pt} w{c}{54pt} w{c}{0pt} X[c] c c w{c}{0pt} X[c] c c}
    \CodeBefore
      \cellcolor{distancehead}{4-4}
      \rectanglecolor{distancebody}{5-4}{7-4}
      \cellcolor{gaphead}{4-8}
    \Body
    \toprule
    \Block{1-2}{Initial condition} & & &
      \Block{1-3}{Final $\norm{x_N-x_\star}^2$} & & & &
      \Block{1-3}{Final $f_N-f_\star$} & & \\
    \cmidrule(lr){1-2}\cmidrule(lr){4-6}\cmidrule(lr){8-10}
    Quantity & Weight $w$ & & Method & Exact & Unique & & Method & Exact & Unique \\
    \midrule
    \Block{1-2}{Strongly convex ($0<\mu<L$)} & & & & & & & & & \\
    $D_w$ & $w\ge0$, $w\ne0$ & &
      \Block{}{\color{white}\sffamily\bfseries\ITEMx{} (ours)} & $\checkmark$ & $\checkmark$ & &
      \Block{}{\bfseries\ITEMwf} & \citep{droriExactOracleComplexity2026} & $\checkmark$ \\
    $\norm{x_0-x_\star}^2$ & $(1,0,0)$ & &
      \ITEM & \citep{taylorOptimalGradientMethod2023}, $(\checkmark)$ & $\checkmark$ & &
      - & \citep{droriExactOracleComplexity2026} & $\checkmark$ \\
    $f_0-f_\star$ & $(0,1,0)$ & &
      - & $\checkmark$ & $\checkmark$ & &
      \ITEMf & \citep{droriExactOracleComplexity2026} & $\checkmark$ \\
    $\norm{g_0}^2$ & $(0,0,1)$ & &
      \TMMGD & \citep{vernimmenLimitedMemoryFirstOrderMethods2026}, $(\checkmark)$ & $\checkmark$ & &
      - & \citep{droriExactOracleComplexity2026} & $\checkmark$ \\
    \midrule[0.3pt]
    \Block{1-2}{Convex ($\mu=0$)} & & & & & & & & & \\
    $D_w$ & $w_x>0$ & &
      \Block{}{Gradient descent\\$0<\eta<2/L$} & $\checkmark$ & $\times$ & &
      \ITEMwf & \citep{droriExactOracleComplexity2026} & $\checkmark$ \\
    $\norm{x_0-x_\star}^2$ & $(1,0,0)$ & &
      \Block{}{Gradient descent\\$0<\eta<2/L$} & $\checkmark$ & $\times$ & &
      \OGM & \citep{droriExactInformationbasedComplexity2017} &
      \citep{grimmerMinimaxOptimalityUniqueness2026}, $(\checkmark)$ \\
    \bottomrule
  \end{NiceTabularX}
\end{table}

\paragraph{Performance estimation and lower-bound constructions.}
\citet{droriPerformanceFirstorderMethods2014} introduced the performance estimation problem (PEP) framework for systematically analyzing worst-case guarantees of first-order methods, which was later used to design new methods \citep{kimOptimizedFirstorderMethods2016,droriEfficientFirstorderMethods2020}.
\citet{taylorSmoothStronglyConvex2017} developed exact interpolation conditions for smooth strongly convex functions, turning the worst-case analysis of a fixed-step method into a finite-dimensional convex problem, and extended this approach to composite convex optimization \citep{taylorExactWorstCasePerformance2017}.
Information-theoretic complexity lower bounds characterize the performance achievable by a finite-budget oracle model \citep{nemirovskyProblemComplexityMethod1983}.
Exact and near-exact lower bounds also arise in composite optimization~\citep{jangComputerassistedDesignAccelerated2026,chariOptimalAccelerationProximal2026}, smooth convex-concave minimax problems~\citep{yoonAcceleratedAlgorithmsSmooth2021}, monotone inclusion~\citep{diakonikolasHalpernIterationNearOptimal2020}, and nonexpansive fixed-point problems~\citep{parkExactOptimalAccelerated2022}.
The resisting-oracle technique establishes lower bounds for deterministic first-order methods by choosing oracle replies as queries arrive and ensuring that all replies are consistent with a single hard instance \citep{nemirovskyProblemComplexityMethod1983}.

\paragraph{Exact optimality for distance criteria.}
For smooth strongly convex functions, the Information-Theoretic Exact Method (\ITEM) \citep{taylorOptimalGradientMethod2023} attains the exact lower bound of \citet{droriOracleComplexitySmooth2022} for the distance criterion~$\E_x^x$.
For the sum of a smooth strongly convex function and a proximable convex function, \citet{upadhyayaOptimalFirstorderMethod2026} show that \methodname{Prox-ITEM} attains the same sharp bound as \ITEM on the ratio of final to initial squared distance to a minimizer.
\TMMGD, which \citet{vernimmenLimitedMemoryFirstOrderMethods2026} reconstructed from the numerical design \ITEMGD of \citet{shuUnifiedTheoryHDuality2026}, is exactly optimal for the gradient-to-distance criterion~$\E_g^x$ (see \cref{sec:concurrent}).
For $0<\mu<L$ and $d\ge N+1$, our \ITEMx family provides a unified construction of minimax-optimal methods for all weighted distance criteria, including the previously open case~$\E_f^x$.
It recovers \ITEM and \TMMGD as the special cases $w=(1,0,0)$ and $w=(0,0,1)$, respectively.
For smooth convex minimization, \citet{grimmerMinimaxOptimalitySubgame2026} develop a subgame-perfect method that attains the minimax value for the remaining query budget given the observed first-order history, and conjecture that \ITEM admits such a refinement.

\paragraph{Exact optimality for function-value criteria.}
In smooth convex minimization, the guarantee of \OGM \citep{kimOptimizedFirstorderMethods2016} for the function-value criterion~$\E_x^f$ matches the lower bound of \citet{droriExactInformationbasedComplexity2017} over gradient-span methods when $d\ge N+1$.
For $d\ge 2N+1$, \citet[Theorem~2.3]{droriExactOracleComplexity2026} established that \ITEMwf$(w)$ attains the minimax value of the weighted function-value criterion~$\E_w^f$ over deterministic first-order methods whose first query is at~$x_0$.
The result holds for every nonzero weight $w\ge0$ when $0<\mu<L$ and for weights with $w_x>0$ when $\mu=0$.
For these weights, we use equality on Drori's hard instance and a dual certificate from exact interpolation to prove that \ITEMwf$(w)$ is the unique optimal fixed-step method when $d\ge N+2$ (\cref{thm:main,prop:convex-wf}).
\citet[Appendix~E]{taylorOptimalGradientMethod2023} first obtained \ITEMf numerically, and \citet{kimDomainSpecificHarnessEndtoEnd2026} later gave a formula for its coefficients and proved a worst-case guarantee.
At the pure initial function-value weight and for $0<\mu<L$, Drori's lower bound matches this guarantee \citep[Proposition~B.3]{droriExactOracleComplexity2026}.

\paragraph{Uniqueness and nonuniqueness of optimal methods.}
For nonexpansive fixed-point problems, \citet{yoonOptimalAccelerationMinimax2024} exhibited methods distinct from the Optimized Halpern Method \citep{liederConvergenceRateHalperniteration2021} that attain the same exact bound \citep{parkExactOptimalAccelerated2022}, and \citet{yoonHinvarianceTheoryComplete2026} characterized the full family of optimal methods.
\citet[Theorem~1.1]{grimmerMinimaxOptimalityUniqueness2026} used triangular factorization to prove that \OGM is the unique optimal fixed-step method for~$\E_x^f$ when $\mu=0$ and $d\ge N+2$.
Their Theorems~1.2 and~1.3 give the same conclusion for \OGMG \citep{kimOptimizingEfficiencyFirstOrder2021} and the Lemniscate method \citep{kimDomainSpecificHarnessEndtoEnd2026} for the final squared gradient norm under an initial function-value gap and an initial squared distance, respectively.
For smooth strongly convex functions and $d\ge N+1$, \citet[Theorem~5.4]{vernimmenLimitedMemoryFirstOrderMethods2026} proved that \ITEMGG is uniquely optimal among fixed-step methods for the ratio of final to initial squared gradient norm, with the upper bound due to \citet{shuUnifiedTheoryHDuality2026}.
For Lipschitz convex minimization, \citet{zollCompleteCharacterizationOptimal2026} used complementary slackness on a hard instance to obtain a polyhedral characterization of optimal subgradient methods.
We use the same principle on our sharp zero-chains (\cref{sec:comp-slack}), and this proof recovers the uniqueness of \OGM \citep[Theorem~1.1]{grimmerMinimaxOptimalityUniqueness2026} as the pure initial-distance case of \cref{prop:convex-wf}.

\subsection{Concurrent work}
\label{sec:concurrent}
\citet[Theorem~4.6, Remark~4.7, and Corollary~4.8]{vernimmenLimitedMemoryFirstOrderMethods2026} independently prove that \TMMGD is anytime optimal for~$\E_g^x$ over gradient-span methods when $d\ge N+1$ and is optimal over all deterministic first-order methods when $d\ge 2N+1$.
Their method, \TMMGD, is the Triple Momentum Method \citep{vanscoyFastestKnownGlobally2018} with a particular initial momentum and coincides with \ITEMx$(0,0,1)$ (\cref{cor:known-methods}).
For $0<\mu<L$ and $d\ge N+1$, we extend anytime optimality to every weighted distance criterion~$\E_w^x$ and prove that \ITEMx$(w)$ is uniquely optimal among fixed-step methods (\cref{thm:itemx-optimal,thm:main}).
At $w=(0,0,1)$, the hard instance of \citet[Section~4.4]{vernimmenLimitedMemoryFirstOrderMethods2026} agrees with ours up to translation and normalization (\cref{sec:lower-distance}).

\section{Main results}
\label{sec:results}
We first present \ITEMx,
prove its anytime optimality over gradient-span methods,
and state the uniqueness results for \ITEMx and \ITEMwf.
Sharp zero-chains give matching lower bounds for both criteria (\cref{sec:envelope}).
We use equality on these instances and dual certificates (\cref{sec:certificate}) to determine the coefficients of each optimal fixed-step method (\cref{sec:uniqueness}).

\subsection{\ITEMx: a new optimal method for the distance criteria}
\label{sec:itemx}
Let $q=\mu/L\in(0,1)$ denote the inverse condition number, and fix a nonzero weight vector $w\ge0$.
\cref{alg:itemx} gives the iteration for \ITEMx$(w)$, with coefficients $A_k$ and $s_k$ determined as follows.
Define recursion parameters
\begin{equation}\label{eq:itemx-constants}
  \effw = w_x - \frac{q}{1-q} w_f,\qquad
  c_1 = \sqrt{w_x + w_f + w_g},\qquad
  c_q = \sqrt{w_x + q w_f + q^2 w_g},
\end{equation}
and \hypertarget{notation:itemx-init}{set} initial values as
\begin{equation*}
  s_0 = \frac{q c_1 + c_q}{c_1 + c_q},\qquad A_0 = \frac{2 w_f}{1 - q},\qquad
  A_1 = \frac{2 (w_x + w_f + q w_g + c_1 c_q)}{(1-q)^2}.
\end{equation*}
Define the remaining coefficients by the forward recursion
\begin{equation}\label{eq:itemx-closed}
  s_k = \frac{\sqrt{(A_k+\effw)(q A_k + \effw)} - \effw}{A_k},\qquad
  A_{k+1} = \frac{A_k}{1 + q - 2 s_k},
  \qquad
  1\le k<N.
\end{equation}
\Cref{item:lem:seq}, which derives the same scalars from the distance lower bound, shows that the recursion is well defined and yields $A_{k+1}>A_k\ge0$, $qA_{k+1}+\effw>0$, and $q<s_k<1$ for $0\le k<N$.

\begin{algorithm}[ht]
\caption{\ITEMx$(w)$}\label{alg:itemx}
\begin{algorithmic}[1]
\Require Initial point $x_0$, horizon $N\ge1$, parameters $L,q$, and coefficients $A_k$, $s_k$.
\State $z_0\gets x_0$, $x_{-1}^+\gets x_0$
\For{$k=0,\ldots,N-1$}
 \State $x_k \gets z_k + \dfrac{A_k}{(1-q)A_{k+1}}\,(x_{k-1}^+-z_k)$\label{line:itemx-query}
 \State $x_k^+ \gets x_k - (1/L)\nabla f(x_k)$
 \State $z_{k+1} \gets z_k - \dfrac{1}{s_k}\bigl(x_k-x_k^+-q(x_k-z_k)\bigr)$\label{line:itemx-center}
\EndFor
\State \Return $x_N=z_N$
\end{algorithmic}
\end{algorithm}

For $N=1$, \cref{alg:itemx} returns $x_1=x_0-\eta g_0$ with $\eta=1/(Ls_0)$.
For $w=(1,0,0)$ and $w=(0,1,0)$, we have $s_0=(1+q)/2$ and $s_0=\sqrt q$, respectively, so $\eta=2/(L+\mu)$ and $\eta=1/\sqrt{L\mu}$, the step sizes in \cref{sec:introduction}.

We now prove the worst-case guarantee of \ITEMx.

\begin{theorem}[Worst-case guarantee of \ITEMx]\label{thm:itemx-guarantee}
Let $N\ge1$, $0<q=\mu/L<1$, and $w\ge0$ with $w\ne0$.
For every $f\in\F_{\mu,L}(\R^d)$, the iterates of \ITEMx$(w)$ satisfy
\begin{equation*}
 \norm{z_k-x_\star}^2\le\frac{D_w}{qA_k+\effw}\qquad(1\le k\le N).
\end{equation*}
Since $x_N=z_N$, the worst-case criterion satisfies $\E^x_w(\ITEMx(w))\le(qA_N+\effw)^{-1}$.
\end{theorem}

\begin{proof}
Define the Lyapunov function by $\Psi_0=D_w$ and, for $1\le k\le N$, by
\begin{equation}\label{eq:itemx-lyapunov-main}
\begin{aligned}
 \Psi_k={}&(qA_k+\effw)\norm{z_k-x_\star}^2\\
 &+\frac{(1-q)A_k}{L}\biggl(f_{k-1}-f_\star-\frac{\mu}{2}\norm{x_{k-1}-x_\star}^2
 -\frac{\norm{g_{k-1}-\mu(x_{k-1}-x_\star)}^2}{2(L-\mu)}\biggr).
\end{aligned}
\end{equation}
Expanding the updates of \cref{alg:itemx} shows that $\Psi_k$ is nonincreasing in $k$ (\cref{itemx:lem:lyapunov}).
The term in parentheses in~\eqref{eq:itemx-lyapunov-main} is nonnegative because the function $f-f_\star-\frac{\mu}{2}\norm{\cdot-x_\star}^2$ is convex and $(L-\mu)$-smooth with minimum value zero \citep[Theorem~3]{taylorSmoothStronglyConvex2017}.
Thus, for~$1\le k\le N$,
\begin{equation*}
 D_w=\Psi_0\ge\Psi_1\ge\cdots\ge\Psi_k\ge(qA_k+\effw)\norm{z_k-x_\star}^2.
\end{equation*}
Dividing by $qA_k+\effw>0$ gives the distance bound.
\end{proof}

For every fixed $w$ and $q\in(0,1)$, the guarantee $(qA_N+\effw)^{-1}$ decays as $\Theta((1-\sqrt q)^{2N})$, which is the accelerated rate of \ITEM (\cref{item:cor:rate}).
For comparison, gradient descent with step size $2/(L+\mu)$ contracts the squared distance to the minimizer by a factor of $\bigl((1-q)/(1+q)\bigr)^2$ per iteration.

\begin{theorem}[Exact optimality of \ITEMx]\label{thm:itemx-optimal}
Let $N\ge1$, $0<q=\mu/L<1$, $d\ge N+1$, and $w\ge0$ with $w\ne0$.
The fixed-step minimax value of~$\E^x_w$ is
\begin{equation*}
 \tau^x_w=(qA_N+\effw)^{-1},
\end{equation*}
which is attained by \ITEMx$(w)$ and also equals $\inf_{M\in\mathcal M}\E^x_w(M)$.
Moreover, for each $1\le k\le N$, stopping \ITEMx$(w)$ after $k$ gradient calls and returning~$z_k$ attains the fixed-step minimax value $(qA_k+\effw)^{-1}$ of~$\E^x_w$ with horizon~$k$.
\end{theorem}

\Cref{sec:sharp-instances} proves \cref{thm:itemx-optimal} by constructing a matching lower bound.
Because \ITEMx (\cref{alg:itemx}) and its coefficients do not depend on the horizon~$N$, the point $z_k$ computed after $k$ gradient calls is also the output of a run with horizon $k$, so the last statement follows from the first with $N=k$.
Thus \ITEMx is \emph{anytime optimal} for the distance criterion.
Over deterministic first-order methods, the infimum is the same value provided that $d\ge 2N+1$ (\cref{prop:deterministic-distance}).

\begin{remark}[Connections with known methods for pure weights]
At the pure distance weight $w=(1,0,0)$, \ITEMx reduces to \ITEM.
The rescaled functions $\{L\Psi_k\}_{k=1}^N$ are the \ITEM Lyapunov functions \citep[Section~2.1, equation~(4)]{taylorOptimalGradientMethod2023}, and $\tau_x^x=(1+qA_N)^{-1}$ recovers the exact bound of \ITEM \citep{taylorOptimalGradientMethod2023,droriOracleComplexitySmooth2022}.
At $w=(0,0,1)$, \ITEMx coincides with \TMMGD.
The rescaled functions $\{\Psi_k/(qA_k)\}_{k=1}^N$ are the \TMMGD Lyapunov functions \citep[Section~4.3, equation~(21)]{vernimmenLimitedMemoryFirstOrderMethods2026}, and \cref{thm:itemx-optimal} recovers the exact optimality of \TMMGD for~$\E_g^x$ over gradient-span methods.
\Cref{cor:known-methods} proves these two identifications.
At $w=(0,1,0)$, \ITEMx gives the first known exactly optimal method for the pure criterion~$\E_f^x$.
\end{remark}

\subsection{Unique optimality of \ITEMx and \ITEMwf}
\label{sec:main-theorem}
For the final squared distance, \cref{thm:itemx-optimal} shows that \ITEMx$(w)$ attains the minimax value of~$\E_w^x$.
For the function-value criterion~$\E_w^f$, \ITEMwf$(w)$ attains the minimax value~$\tau_w^f$ (\cref{sec:sharp-instances}).
\citet[Theorem~2.3]{droriExactOracleComplexity2026} established this value for $d\ge 2N+1$ over deterministic first-order methods whose first query is at~$x_0$.
We show that, for each criterion, attaining its minimax value determines the entire cumulative array~$C$ of a fixed-step method.
This certifies the unique optimality of \ITEMx$(w)$ and \ITEMwf$(w)$ (\cref{thm:main}).

\Cref{alg:itemwf} gives the iteration for \ITEMwf$(w)$.
Write $A_k^x$ and $A_k^f$ for the scalar sequences of \ITEMx and \ITEMwf, respectively.
Note that the scalar parameters of \ITEMwf depend on the horizon~$N$.
\Cref{sec:lower-wf} gives the boundary condition that determines $A_{N+1}^f$ and the backward recursion for the remaining scalars.
For $0<q<1$ and $d\ge N+1$, the fixed-step minimax value $\tau_w^f=L/\bigl((1-q)A_{N+1}^f\bigr)$ also equals $\inf_{M\in\mathcal M}\E_w^f(M)$.
This value is the exact minimax value of \citet[Theorem~2.3]{droriExactOracleComplexity2026} expressed through~$A_{N+1}^f$ (\cref{lem:wf-scalars}).

\begin{algorithm}[ht]
\caption[\ITEMwf$(w)$]{\ITEMwf$(w)$ \citep[Algorithm~1]{droriExactOracleComplexity2026}}\label{alg:itemwf}
\begin{algorithmic}[1]
\Require $x_0$, $N\ge1$, $L,q$, and the scalars $A_k=A_k^f$, $\sigma_k$, and $\zeta_k$ in \eqref{eq:wf-algorithm-scalars}.
\State $z_0\gets x_0$, $v_{-1}\gets x_0$
\For{$k=0,\ldots,N-1$}
 \State $x_k\gets z_k+\dfrac{A_{N+1}-A_{k+1}}{(1-q)A_{k+1}}\,(z_k-v_{k-1})$
 \State $x_k^+\gets x_k-(1/L)\nabla f(x_k)$
 \State $v_k\gets v_{k-1}-\dfrac{\zeta_{k+1}}{\sigma_{k+1}}\bigl(x_k-x_k^+-q(x_k-z_k)\bigr)$
 \State $z_{k+1}\gets v_k+\dfrac{A_{k+1}}{A_{N+1}}\,(x_k^+-v_k)$
\EndFor
\State \Return $x_N=z_N$
\end{algorithmic}
\end{algorithm}

\begin{theorem}[Unique optimality]\label{thm:main}
Let $N\ge1$, $0<q=\mu/L<1$, and $w\ge0$ with $w\ne0$.
  \begin{enumerate}
    \item[(a)]
      If $d\ge N+1$, then \ITEMx$(w)$ is uniquely optimal for the distance criterion~$\E^x_w$.
    \item[(b)]
      If $d\ge N+2$, then \ITEMwf$(w)$ is uniquely optimal for the function-value criterion~$\E_w^f$.
  \end{enumerate}
\end{theorem}

We prove \cref{thm:main} in \Cref{sec:uniqueness}.
The extra dimension in \cref{thm:main}(b) comes from including the gradient at the output point in the Gram matrix used to prove uniqueness, which then has order~$N+2$.
The proof of certificate existence uses $d\ge N+2$ to realize every feasible Gram matrix in~$\R^d$ (\cref{app:certificate}).

\begin{corollary}[\ITEM, \TMMGD, \ITEMf, and \OGM]
  \label{cor:known-methods}
  Let $N\ge1$.
  \begin{enumerate}
  \item[(a)] If $0<q<1$ and $d\ge N+1$, then \ITEM is uniquely optimal for $\E_x^x$ and \TMMGD is uniquely optimal for $\E_g^x$.
  \item[(b)] If $0<q<1$ and $d\ge N+2$, then \ITEMf is uniquely optimal for $\E_f^f$.
  \item[(c)] If $q=0$ and $d\ge N+2$, then \OGM is uniquely optimal for $\E_x^f$ \citep[Theorem~1.1]{grimmerMinimaxOptimalityUniqueness2026}.
  \end{enumerate}
\end{corollary}

\begin{proof}
  Each pure criterion is a special case of the weighted family up to positive scaling.
  For $d\ge N+1$, \TMMGD attains the infimum of~$\E_g^x$ over~$\mathcal M$ \citep[Theorem~4.6]{vernimmenLimitedMemoryFirstOrderMethods2026}.
  \ITEM attains the lower bound of \citet[Corollary~4]{droriOracleComplexitySmooth2022} for~$\E_x^x$ \citep[Section~2.3]{taylorOptimalGradientMethod2023}, and \ITEMf \citep[Section~4.2]{kimDomainSpecificHarnessEndtoEnd2026} attains that of \citet[Theorem~2.3]{droriExactOracleComplexity2026} for~$\E_f^f$ \citep[Proposition~B.3]{droriExactOracleComplexity2026}.
  These two lower bounds are stated over deterministic first-order methods for $d\ge 2N+1$, but their hard instances are zero-chains in~$\R^{N+1}$ \citep[Appendix~A]{droriOracleComplexitySmooth2022}, \citep[Proposition~3.10]{droriExactOracleComplexity2026}.
  The extra $N$ dimensions serve only to extend the bounds from gradient-span methods to deterministic methods \citep[Section~2]{droriOracleComplexitySmooth2022}, \citep[Lemma~3.2]{droriExactOracleComplexity2026}, so the same bounds hold over~$\mathcal M$ for $d\ge N+1$.
  Thus, for $d\ge N+1$, each of these fixed-step methods attains the infimum of its criterion over~$\mathcal M$, and hence the fixed-step minimax value.
  Under the dimension bounds of (a) and (b), \cref{thm:main} then identifies their cumulative arrays with those of \ITEMx$(1,0,0)$, \ITEMx$(0,0,1)$, and \ITEMwf$(0,1,0)$, respectively, so these methods are uniquely optimal.
  Case~(c) follows from \cref{prop:convex-wf} with $w=(1,0,0)$.
\end{proof}

\section{Sharp zero-chains and exact optimality}
\label{sec:envelope}

For each weighted criterion, we construct a hard instance $(W,x_0)$ that gives a lower bound on the infimum of the criterion over~$\mathcal M$.
The function $W$ is a zero-chain, defined as follows.
Fix a starting point $x_0$ and a chain of subspaces
\begin{equation*}
 \{0\}=V_0\subset V_1\subset\cdots\subset V_N,\qquad \dim V_k=k.
\end{equation*}
A differentiable function $W$ is a \emph{zero-chain} with respect to $x_0$ and this chain if $\nabla W(x)\in V_{k+1}$ for every $x\in x_0+V_k$ and every $0\le k<N$ \citep[cf.][Definition~3]{carmonLowerBoundsFinding2020}.
We call this condition the \emph{zero-chain property}.
For a gradient-span method, this property restricts each query to revealing at most one new direction along the chain, so induction on $k$ gives $x_k\in x_0+V_k$ for $0\le k\le N$.

Locating the minimizer amounts to recovering the \emph{displacement} $\Delta x:=x_0-x_\star$ from the minimizer $x_\star$ to the starting point $x_0$.
If a subspace $V$ contains the first $N$ gradients, then $x_N-x_0\in V$ and $\norm{x_N-x_\star}\ge\dist(\Delta x,V)$, as illustrated in \cref{fig:star-chain} (left).
On a zero-chain, the subspace $V_N$ contains the first $N$ gradients of every gradient-span method, so this bound is positive whenever $\Delta x\notin V_N$.

We call a zero-chain \emph{sharp} for a given criterion and horizon if the lower bound it yields equals the infimum of the criterion over~$\mathcal M$.
Since the zero-chain property restricts the output of every gradient-span method to the affine subspace $x_0+V_N$, this lower bound is the \emph{restricted minimum}
\begin{equation*}
 \min_{x\in x_0+V_N}\frac{\norm{x-x_\star}^2}{D_w}
 \qquad\text{or}\qquad
 \min_{x\in x_0+V_N}\frac{W(x)-W(x_\star)}{D_w}
\end{equation*}
for the distance or function-value criterion.
A point of $x_0+V_N$ attaining it is a \emph{restricted minimizer}.
For each criterion, our goal is a sharp zero-chain whose restricted minimum matches the distance guarantee of \ITEMx or recovers Drori's exact function-value bound for \ITEMwf~\citep{droriExactOracleComplexity2026}.

We construct the hard instances at $L=1$ and scale them to obtain lower bounds at general $L$.

\begin{assumption}[Normalization]\label{assumption:normalization}
  In the construction and certificate calculations, we take $f\in\F_{q,1}(\R^d)$ with $L=1$ and $\mu=q\in[0,1)$.
  We choose hard instances with $D_w=1$.
  For each fixed-step method, \cref{lem:normalization} allows us to restrict either worst-case supremum to instances with $D_w=1$ and recover the criterion at general $L$.
  For a hard instance $W\in\F_{q,1}(\R^d)$, the function $LW\in\F_{\mu,L}(\R^d)$ has the same $D_w$ and, since $\nabla(LW)=L\nabla W$, the same zero-chain property.
  Hence a lower bound over $\mathcal M$ obtained at $L=1$ holds at general $L$ for $\E^x_w$ and, multiplied by $L$, for $\E^f_w$.
\end{assumption}

\subsection{Zero-chain construction}
\label{sec:star-chains}

We construct $W$ as the sum of the quadratic $x\mapsto (q/2) \norm{x-x_\star}^2$ and a convex $(1-q)$-smooth envelope determined by the convex hull of prescribed vectors.
Fix $x_\star\in\R^d$ and let $\mathcal K\subseteq\R^d$ be a closed convex set containing the origin.
Define $W=W_{q,\mathcal K}$ by
\begin{equation}\label{eq:envelope}
  W_{q,\mathcal K}(x)
  := \frac{q}{2}\norm{x-x_\star}^2
     + \max_{h\in\mathcal K}
       \left\{\ip{x-x_\star}{h}-\frac{\norm{h}^2}{2(1-q)}\right\}.
\end{equation}
Let $h(x)$ denote the unique maximizer in~\eqref{eq:envelope}, and let $T(x) = (1-q) (x - x_\star)$ be the scaled displacement.
Completing the square and conjugate duality~\citep[Theorem~2]{taylorSmoothStronglyConvex2017} give
\begin{equation}\label{eq:envelope-maximizer}
  h(x)=\Pi_{\mathcal K}(T(x)),
  \qquad
  \nabla W(x)=q(x-x_\star)+h(x).
\end{equation}
The maximization term is convex and $(1-q)$-smooth, so $W\in\F_{q,1}$.
Since $0\in\mathcal K$, we have $W(x_\star)=\min_x W(x)=0$.

For fixed $q$ and $x_\star$, the set $\mathcal K$ determines $W$.
The following definition builds $\mathcal K$ and $x_0$, and hence the instance $(W,x_0)$, from the parameters $(\Delta x,\bar u_0,\ldots,\bar u_N)$.

\begin{definition}[Zero-chain construction]\label{def:star-chain}
Fix an integer $N\ge 1$, and let $\Delta x,\bar u_0,\ldots,\bar u_N\in\R^d$ be given.
Assume that $\bar u_0,\ldots,\bar u_{N-1}$ are linearly independent.
For $0\le i<N$, let $\bar d_i=\bar u_i-\bar u_{i+1}$, and suppose that
\begin{align*}
 \text{(S1)}\quad &\ip{\bar d_i}{\bar u_j}=0 &&(0\le j<i<N),\\
 \text{(S2)}\quad &\ip{\bar d_i}{\Delta x-\bar u_i}\ge0 &&(0\le i<N),\\
 \text{(S3)}\quad &\ip{\bar d_i}{\Delta x}\ge0 &&(0\le i<N).
\end{align*}
For $0\le k\le N$, let
\begin{equation*}
 \mathcal K_k = \conv\{\bar u_0,\ldots,\bar u_k\}-q\Delta x,\qquad
 V_k = \spanop\{\bar u_0,\ldots,\bar u_{k-1}\}.
\end{equation*}
By independence, $\{0\}=V_0\subset V_1\subset\cdots\subset V_N$ is a chain of subspaces with $\dim V_k=k$.
Set $\mathcal K=\conv(\mathcal K_N\cup\{0\})$.
If $0\notin\mathcal K_N$, suppose in addition that there is a point $p\in\mathcal K_N$ such that
\begin{equation*}
  \text{(R)}\quad p\perp V_{N-1},\qquad
  \ip{p}{\Delta x-\bar u_j} \ge 0 \qquad
  (0\le j<N).
\end{equation*}
For any $x_\star\in\R^d$, set $x_0=x_\star+\Delta x$ and let $W=W_{q,\mathcal K}$ be given by \eqref{eq:envelope}.
The parameters satisfy the \emph{tightness conditions} if $\ip{\bar d_i}{\Delta x-\bar u_i}=0$ and $\ip{\bar d_i}{\Delta x}>0$ for every $0\le i<N$.
\end{definition}

At each iterate $x_i$, define the \emph{shifted gradient} $h_i$ and the \emph{oracle vector} $u_i$ by
\begin{equation}\label{eq:oracle-vector}
  h_i := g_i-q(x_i-x_\star),\qquad
  u_i := h_i+q\Delta x = g_i-q(x_i-x_0).
\end{equation}
By \eqref{eq:oracle-vector}, the method can compute $u_i$ from $x_i$ and the observed gradient $g_i$.
For any gradient-span method, induction on $i$ gives $\spanop\{u_0,\ldots,u_{i-1}\}=\spanop\{g_0,\ldots,g_{i-1}\}$.
The instance fixes the \emph{prescribed oracle vectors} $\bar u_i$ for all methods, whereas each method generates its own iterates $x_i$ and oracle vectors $u_i$.
Their order determines the differences $\bar d_i$ and subspaces $V_i$ used in (S1)--(S3) and (R).

Write $\bar h_i=\bar u_i-q\Delta x$ for $0\le i\le N$, so that $\mathcal K_k=\conv\{\bar h_0,\ldots,\bar h_k\}$.
At each iterate $x_i$ on $W$, \eqref{eq:envelope-maximizer} and \eqref{eq:oracle-vector} give $h_i=h(x_i)=u_i-q\Delta x$.

\begin{proposition}[Zero-chain]
  \label{prop:zero-chain}
  Let $\Delta x,\bar u_0,\ldots,\bar u_N$ satisfy the assumptions of \cref{def:star-chain}.
  Fix $x_\star\in\R^d$, and let $W=W_{q,\mathcal K}$ with $\mathcal K=\conv(\mathcal K_N\cup\{0\})$ and $x_0=x_\star+\Delta x$.
  Then for every $0\le k<N$ and every $x\in x_0+V_k$, we have $h(x)\in\mathcal K_k$, and the convex representation $h(x)=\sum_{j\le k}\rho_j\bar h_j$ is unique.
  Consequently, $W$ satisfies the zero-chain property with respect to $x_0$ and the chain $V_0,\ldots,V_N$.
  Moreover, $\nabla W(x)\notin V_k$ if and only if $\rho_k>0$.
\end{proposition}

The proof of \cref{prop:zero-chain} is in \cref{app:star-chains}.
\citet[Definition~3.1 and Proposition~3.7]{droriExactOracleComplexity2026} states the zero-chain condition in coordinate subspaces and proves the corresponding projection and gradient inclusions for the chains constructed there.

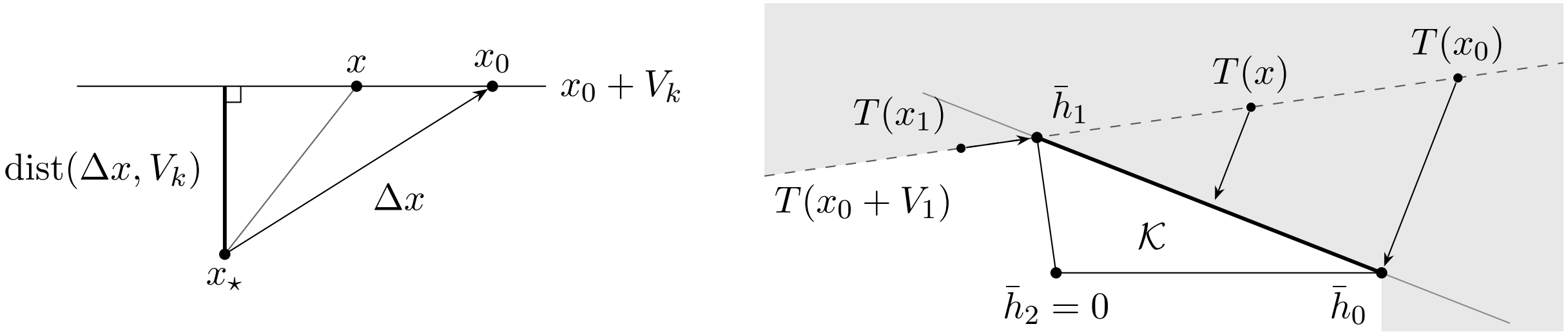
\begin{figure}[!ht]
  \centering
  \begin{minipage}[c]{0.46\linewidth}\centering
  \begin{tikzpicture}[x=0.82cm,y=0.82cm,font=\small]
    \coordinate (foot) at (0,0);
    \coordinate (star) at (0,-2.10);
    \coordinate (x) at (1.65,0);
    \coordinate (x0) at (3.35,0);
    \draw[thin] (-1.85,0) -- (4.02,0) node[right] {$x_0+V_k$};
    \draw[black!60] (star) -- (x);
    \draw[-{Stealth[length=4.5pt]},shorten >=1.5pt] (star) -- (x0)
      node[midway,below right] {$\Delta x$};
    \draw[line width=1.1pt] (star) -- (foot)
      node[midway,left=2pt] {$\dist(\Delta x,V_k)$};
    \draw[thin] (0,-0.20) -- (0.20,-0.20) -- (0.20,0);
    \fill (star) circle (1.65pt) node[below] {$x_\star$};
    \fill (x) circle (1.65pt) node[above] {$x$};
    \fill (x0) circle (1.65pt) node[above] {$x_0$};
  \end{tikzpicture}
  \end{minipage}\hfill
  \begin{minipage}[c]{0.52\linewidth}\centering
  \begin{tikzpicture}[x=0.82cm,y=0.82cm,font=\small,
    projection/.style={-{Stealth[length=4pt,width=3pt]},shorten <=1.5pt,shorten >=2pt}]
    \coordinate (h0) at (4.075,0);
    \coordinate (h1) at (-0.239,1.692);
    \coordinate (h2) at (0,0);
    \coordinate (t0) at (5.03,2.436);
    \coordinate (t)  at (2.44,2.07);
    \coordinate (t1) at (-1.19,1.557);
\fill[black!9] (-3.65,1.21) -- (h1) -- (h0) -- (4.075,-0.73)
      -- (6.35,-0.73) -- (6.35,3.37) -- (-3.65,3.37) -- cycle;
    \draw[thin,black!45] (-1.67,2.25) -- (5.68,-0.63);
    \draw[thin,black!65,dashed] (-3.65,1.21) -- (6.35,2.625);
    \draw[thin] (h1) -- (h2) -- (h0);
    \draw[line width=1.1pt] (h0) -- (h1);
    \draw[projection] (t1) -- (h1);
    \draw[projection] (t) -- (1.957,0.831);
    \draw[projection] (t0) -- (h0);
    \fill (h0) circle (1.65pt) node[below left] {$\bar h_0$};
    \fill (h1) circle (1.65pt) node[above right] {$\bar h_1$};
    \fill (h2) circle (1.65pt) node[below] {$\bar h_2=0$};
    \fill (t0) circle (1.35pt) node[above] {$T(x_0)$};
    \fill (t)  circle (1.35pt) node[above] {$T(x)$};
    \fill (t1) circle (1.35pt) node[above left] {$T(x_1)$};
    \node at (1.20,0.46) {$\mathcal K$};
    \node[below right,inner sep=2pt] at (-3.62,1.20) {$T(x_0+V_1)$};
  \end{tikzpicture}
  \end{minipage}
  \caption{(Left) The perpendicular distance from $x_\star$ to $x_0+V_k$ is $\dist(\Delta x,V_k)$.
  (Right) Our zero-chain for $\E_x^x$ with $N=2$ and $q=1/4$, for which $\bar h_2=0$.
  The dashed projection of $T(x_0+V_1)$ onto the plane of $\mathcal K$ lies in the shaded region whose points project onto $[\bar h_0,\bar h_1]$.}
  \label{fig:star-chain}
\end{figure}

\begin{example}[Geometric interpretation]
Consider our zero-chain for the distance criterion $\E_x^x$ with $N=2$ and $q=1/4$, for which $\bar h_2=0$ (\cref{tab:sharp-instances}).
In \cref{fig:star-chain} (right), the scaled query locations $T(x)$ for $x\in x_0+V_1$ project into the segment $\mathcal K_1=[\bar h_0,\bar h_1]$, as \cref{prop:zero-chain} asserts for $k=1$.
At $x_0$, \cref{prop:zero-chain} with $k=0$ gives $h(x_0)=\bar h_0$, so the nonzero vector $T(x_0)-\bar h_0$ is an outward normal to $\mathcal K$ at $\bar h_0$.
Since this instance satisfies the tightness conditions (\cref{prop:sharp-data-main}), the supporting line with this normal, drawn thin in the figure, contains $\bar h_1$, and $\bar h_2=0$ lies strictly below it (see \eqref{eq:tight-edge-differences}).
\end{example}

\subsection{Sharpness and exact optimality}
\label{sec:sharp-instances}
The zero-chain property in \cref{prop:zero-chain} holds for every $q\in[0,1)$.
This subsection treats $q>0$, and \cref{app:convex} gives the sharp function-value bound for $q=0$.

For each criterion, we choose the displacement $\Delta x$ and prescribed oracle vectors $\bar u_0,\ldots,\bar u_N$ as functions of $N$, $q$, and $w$.
\Cref{tab:sharp-instances} summarizes the resulting instances.
For each instance, $\mathcal K$ is a simplex with vertices $\bar h_0,\ldots,\bar h_N$ and an additional vertex $0$ if $0\notin\mathcal K_N$ (\cref{lem:coordinate-assumptions,lem:wf-chain}).

\begin{table}[!ht]
  \centering
  \caption{Our zero-chains $(W,x_0)$ for $0<q<1$ and for \ITEMwf at $q=0$ with $w_x>0$, where $W=W_{q,\mathcal K}$, $\mathcal K=\conv\{0,\bar h_0,\ldots,\bar h_N\}$ and $\bar h_j=\bar u_j-q\Delta x$.
  The notation $\operatorname{ri}$ denotes relative interior.}
  \label{tab:sharp-instances}
  \begingroup
  \small
  \renewcommand{\arraystretch}{1.25}
   \setlength{\tabcolsep}{4pt}
   \begin{tabular}{@{}lll@{}}
  \toprule
  Method & Prescribed $\bar u_j$ & Origin relative to $\mathcal K_N$\\
  \midrule
  \ITEMx & \eqref{eq:itemx-coordinates} & $\bar h_N=0$\\
  \ITEMwf & \eqref{eq:coordinate-oracle-vectors}, \eqref{eq:wf-geometry-data}, \eqref{eq:wf-gamma} &
    \begin{tabular}[t]{@{}l@{}}
      $0\in\operatorname{ri}\mathcal K_N$ ($0<q<1$ and $w_x=0$)\\
      $0\notin\mathcal K_N$ ($0\le q<1$ and $w_x>0$)
    \end{tabular}\\
  \bottomrule
  \end{tabular}
  \endgroup
  \par\smallskip\raggedright
\end{table}

\begin{proposition}[Restricted minima on the zero-chains]
  \label{prop:sharp-data-main}
For each criterion in \cref{thm:main}, the normalized instance $(W,x_0)$ in \cref{tab:sharp-instances} lies in $\R^{N+1}$ and satisfies the construction and tightness conditions of \cref{def:star-chain}, with $D_w=1$, $W=W_{q,\mathcal K}$, and $W(x_\star)=0$.
The minima over $x_0+V_N$ are
\begin{equation}\label{eq:final-minima}
 \begin{cases}
 \displaystyle\min_{x\in x_0+V_N}\norm{x-x_\star}^2=(qA_N^x+\effw)^{-1},&\E^x_w,\\
 \displaystyle\min_{x\in x_0+V_N}W(x)=\bigl((1-q)A_{N+1}^f\bigr)^{-1},&\E_w^f
 \end{cases}.
\end{equation}
Here $A^x$ and $\effw$ are defined in \cref{sec:itemx}, and $A^f$ is defined in \cref{sec:lower-wf}.
At every point of $x_0+V_{N-1}$, the squared distance to $x_\star$ or the function-value gap, respectively, is strictly larger than the displayed minimum.
Finally, the minimum in \eqref{eq:final-minima} is attained at a unique point $\bar x_N\in x_0+V_N$, and $h(\bar x_N)=\bar h_N$ for $\E_w^f$.
\end{proposition}

\begin{proof}
\Cref{lem:coordinate-assumptions} gives the construction and tightness conditions for the parameters chosen in \cref{sec:lower-distance,sec:lower-wf}, and we scale the resulting instances in $\R^{N+1}$ to $D_w=1$.
At $x_\star$, the maximum in \eqref{eq:envelope} is attained at $h=0$ because $0\in\mathcal K$, so $W(x_\star)=0$.
\Cref{prop:distance-minimum} gives the unique closest point to $x_\star$ in $x_0+V_N$, its normalized squared distance, and the strictly larger minimum on $x_0+V_{N-1}$.
\Cref{prop:wf-minimum} gives the normalized function-value minimum and shows that every point in $x_0+V_{N-1}$ has strictly larger value.
It also gives the unique restricted minimizer for $q>0$ and its shifted gradient $\bar h_N$.
\end{proof}

The distance lower bound has a simple coordinate interpretation.
Let $x_\star=0$ and fix an orthonormal basis $\mathbf{e}_0,\ldots,\mathbf{e}_N$ of $\R^{N+1}$.
For the \ITEMx instance, the starting point and prescribed oracle vectors have the form
\begin{equation}\label{eq:itemx-coordinates}
 x_0=\Delta x=\sum_{\ell=0}^N\delta_\ell \mathbf{e}_\ell,\qquad
 \bar u_j=q\sum_{\ell<j}\delta_\ell \mathbf{e}_\ell+s_j\delta_j \mathbf{e}_j
 \quad(0\le j\le N),
\end{equation}
where $\delta_j=\ip{\Delta x}{\mathbf{e}_j}>0$.
For this zero-chain, use the \ITEMx coefficients $s_j$ from \cref{sec:itemx} for $0\le j<N$ and set $s_N=q$, which maximizes the lower bound (\cref{sec:lower-distance}).
Thus $\bar u_N=q\Delta x$ and $V_N=\spanop\{\mathbf{e}_0,\ldots,\mathbf{e}_{N-1}\}$.
Every point in $x_0+V_N$ retains the component $\delta_N\mathbf{e}_N$, and the closest point to $x_\star = 0$ is $\delta_N\mathbf{e}_N$ itself.
Telescoping the scalar identities gives $D_w=(qA_N^x+\effw)\delta_N^2$.
Normalizing $D_w=1$ yields the squared distance in \eqref{eq:final-minima}.

We now show that our distance zero-chain is sharp and that the \ITEMx guarantee is optimal over all gradient-span methods.

\begin{proof}[Proof of \cref{thm:itemx-optimal}]
Fix the distance criterion and $d\ge N+1$, and take the instance $W$ from \cref{prop:sharp-data-main} with $\mathbf e_0,\ldots,\mathbf e_N$ in \eqref{eq:itemx-coordinates} orthonormal in $\R^d$.
Since \cref{def:star-chain} and \eqref{eq:envelope} are stated in $\R^d$ and the parameters lie in $\spanop\{\mathbf e_0,\ldots,\mathbf e_N\}$, $D_w=1$ and \eqref{eq:final-minima} still hold.
For every $M\in\mathcal M$, \cref{prop:zero-chain} and induction give $x_i\in x_0+V_i$ for $0\le i\le N$.
Since $D_w=1$ on $W$, the first minimum in \eqref{eq:final-minima} gives
\begin{equation*}
 \E_w^x(M)\ge\min_{x\in x_0+V_N}\norm{x-x_\star}^2
 =\frac{1}{qA_N^x+\effw}.
\end{equation*}
By \cref{thm:itemx-guarantee}, the fixed-step method \ITEMx$(w)$ attains the matching upper bound.
Since $A_N^x=A_N$ for \ITEMx, we have $\inf_{M\in\mathcal M}\E_w^x(M)=\tau_w^x=(qA_N+\effw)^{-1}$.
\end{proof}

For the function-value criterion, the same confinement on our zero-chain gives $W(x_N)-W(x_\star)\ge 1/((1-q)A_{N+1}^f)$ by the second minimum in \eqref{eq:final-minima}.
For $d\ge N+1$, the matching upper bound for \ITEMwf$(w)$ in \cref{sec:function}, also proved by \citet[Theorem~6.5]{droriExactOracleComplexity2026}, gives
\begin{equation}\label{eq:minimax-wf}
 \inf_{M\in\mathcal M}\E_w^f(M)=\tau_w^f=\E_w^f(\ITEMwf(w))=\frac{L}{(1-q)A_{N+1}^f}.
\end{equation}

\subsection{Behavior of optimal methods on the sharp zero-chains}
\label{sec:optimal-behavior}

On a zero-chain $W$, the gradient at each query point $x_k\in x_0+V_k$ satisfies $g_k=\nabla W(x_k)\in V_{k+1}$.
We say that the $k$-th query \emph{advances the chain} if $g_k\notin V_k$.

Under \cref{assumption:normalization}, take $d\ge N+1$, consider either criterion for $q>0$ or the function-value criterion for $q=0$ with $w_x>0$, and let $W$ be the corresponding sharp zero-chain in \cref{tab:sharp-instances}.
The sharpness results above for $q>0$ and in \cref{app:convex} for $q=0$ give the minimax value as the restricted minimum on $x_0+V_N$.
At every point of $x_0+V_{N-1}$, the squared distance to $x_\star$ or the function-value gap is strictly larger than this minimum, by \cref{prop:sharp-data-main} for $q>0$ and \cref{prop:wf-minimum} for $q=0$.
Since $W$ does not depend on the method, these two facts constrain every optimal method on $W$.

\begin{corollary}[Chain advancement]
  \label{cor:advance}
  On the corresponding sharp zero-chain $W$, every optimal gradient-span method advances the chain at each query $k=0,\ldots,N-1$.
  Equivalently, by \cref{prop:zero-chain}, its shifted gradients on $W$ have unique convex representations
  \begin{equation}
    \label{eq:advance}
    h_k=\sum_{j\le k}\rho_{k,j}\bar h_j,\qquad \rho_{k,j}\ge0,\quad \sum_{j\le k}\rho_{k,j}=1,\quad \rho_{k,k}>0\qquad(0\le k<N).
  \end{equation}
  Moreover, every optimal fixed-step method satisfies $C_{i,i-1} \ne 0$ for $1 \le i \le N$.
\end{corollary}

\begin{proof}
  Suppose the $j$-th query failed to advance the chain, \ie, $g_j\in V_j$.
  Induction using the gradient-span condition gives $x_i \in x_0 + V_{i-1}$ for every $i > j$, therefore  $x_N \in x_0+V_{N-1}$.
  Then the final squared distance or function-value gap is strictly larger than the minimax value, contradicting the method's guarantee on $W$.
  Since $x_k \in x_0+V_k$, \cref{prop:zero-chain} gives the convex representation of $h_k=h(x_k)$ over $\bar h_0,\ldots,\bar h_k$, and $g_k\notin V_k$ if and only if $\rho_{k,k}>0$.

  Now, suppose an optimal fixed-step method has $C_{i,i-1}=0$ for some $1\le i\le N$.
  Then \eqref{eq:method} gives $x_i\in x_0+V_{i-1}$, since $g_j\in V_{j+1}$ for $j<i-1$.
  If $i<N$, the zero-chain property gives $g_i\in V_i$, contradicting chain advancement.
  If $i=N$, the strict bound on $x_0+V_{N-1}$ contradicts optimality.
\end{proof}

\begin{corollary}[Terminal iterate and shifted gradient]\label{cor:terminal}
On the corresponding sharp zero-chain $W$, the output $x_N$ of every optimal gradient-span method attains the restricted minimum on $x_0+V_N$.
If $q>0$, then $x_N=\bar x_N$.
For the function-value criterion, $h_N=\bar h_N$.
\end{corollary}
\begin{proof}
The zero-chain property confines $x_N$ to $x_0+V_N$, where the minimum equals the method's worst-case guarantee.
Thus $x_N$ attains the minimum.
For $q>0$, \cref{prop:sharp-data-main} gives the unique restricted minimizer $\bar x_N$.
For the function-value criterion, \cref{prop:wf-minimum} gives $h(x)=\bar h_N$ at every restricted minimizer $x$.
\end{proof}

By \cref{cor:terminal}, every optimal method on $W$ satisfies $x_N=\bar x_N$ when $q>0$ and $u_N=\bar u_N$ for the function-value criterion.
We next derive the certificate constraints used to show that optimal fixed-step methods also generate the prescribed oracle vectors $u_i=\bar u_i$ at the intermediate queries $0\le i<N$.

\section{From optimality to certificate constraints}
\label{sec:certificate}
In this section, we use exact interpolation and duality to obtain, for each optimal fixed-step method, a dual certificate of its worst-case guarantee built from nonnegative multipliers on the interpolation inequalities.
Equality on $W$ restricts which interpolation multipliers can be positive and gives equations for the multipliers and a recurrence for the method coefficients.
These equations will later be used  in \cref{sec:uniqueness} to determine the cumulative array of each optimal fixed-step method.

\subsection{Certificates from exact interpolation and duality}
\label{sec:certificates}

Let $\idxset$ be the set of indices $\{0, \dots, N-1, \star\}$ for the distance criteria and $\{0, \dots, N-1, N, \star\}$ for the function-value criteria.
For $f\in\F_{q,1}(\R^d)$, define its shifted function $\phi(x):=f(x)-f_\star-(q/2)\norm{x-x_\star}^2$, which is $(1-q)$-smooth convex~\citep[Theorem~3]{taylorSmoothStronglyConvex2017}.
Write its value and gradient at each iterate $x_k$ as
\begin{equation}\label{eq:shifted-notation}
  \phi_k := \phi(x_k) =
    f_k - f_\star
    - (q/2) \norm{x_k - x_\star}^2,\qquad
  h_k = \nabla \phi (x_k)
  \qquad(k\in\idxset).
\end{equation}
Then this $h_k$ is the shifted gradient in~\eqref{eq:oracle-vector}.
In particular, $\phi_\star=0$ and $h_\star=0$.

From the interpolation conditions for $(1-q)$-smooth convex functions,
\begin{equation}\label{eq:residual}
 \islack_{i,j}=\phi_i-\phi_j-\ip{h_j}{x_i-x_j}
                      -\frac{\norm{h_i-h_j}^2}{2(1-q)}\ge0
                      \qquad(i,j\in\idxset,\ i\ne j)
\end{equation}
holds true.
Conversely, if the set of triples $\{(x_k, \phi_k, h_k)\}_{k \in \idxset}$ satisfies \eqref{eq:residual} for any distinct indices $i, j \in \idxset$, 
then there exists a $(1-q)$-smooth convex function $\phi$ such that $\phi(x_k) = \phi_k$ and $\nabla \phi (x_k) = h_k$ for every $k \in \idxset$~\citep[Corollary~1]{taylorSmoothStronglyConvex2017}.
We call $\islack_{i,j}$ the \emph{interpolation slack} of the pair $(i,j)$ and say that the inequality is tight when $\islack_{i,j}=0$.

The \emph{upper-bound slack} is
\begin{equation}\label{eq:upper-bound-slack}
 \certgap=
 \begin{cases}
  \tau_w^x D_w-\norm{x_N-x_\star}^2, & \text{for the distance criteria } \E_w^x,\\
  \tau_w^f D_w-(f_N-f_\star), & \text{for the function-value criteria } \E_w^f.
 \end{cases}
\end{equation}
The worst-case guarantee of an optimal fixed-step method $C$ makes this slack nonnegative on every instance.
We show that this slack is the sum of a nonnegative linear combination of the interpolation slacks and a sum-of-squares remainder.

To establish this identity, we express these slacks in the \hypertarget{notation:gram-data}{\emph{Gram representation}} $Y = (G,F)$ with $G = P^T P \in \symm^{|\idxset|}$ and $F = (\phi_k)_{k \in \idxset \setminus \{\star\}} \in \R^{|\idxset| - 1}$, with
\begin{equation*}
  P=
  \begin{cases}
    \begin{bmatrix}\Delta x & u_0 & \cdots & u_{N-1}\end{bmatrix}\in\R^{d\times(N+1)}, & \text{for the distance criteria } \E_w^x,\\
    \begin{bmatrix}\Delta x & u_0 & \cdots & u_{N}\end{bmatrix}\in\R^{d\times(N+2)}, & \text{for the function-value criteria } \E_w^f.
  \end{cases}
\end{equation*}
\hypertarget{notation:oracle-array}{For a cumulative array $C$, let $J=C(I+qC)^{-1}$} be its \emph{oracle-vector array}.
By \cref{lem:parametrizations}, the map $C\mapsto J$ is a bijection on the set of strictly lower triangular real arrays and gives
\begin{equation*}
  x_i-x_\star=\Delta x-\sum_{j<i}J_{i,j}u_j
  \qquad(0\le i\le N).
\end{equation*}
This formula and the oracle-vector identity~\eqref{eq:oracle-vector} express $x_i-x_\star$ and the gradients $g_k,h_k$ for $k\in\idxset\setminus\{\star\}$ as fixed linear combinations of the columns of $P$.
Their inner products are therefore linear in $G$.
Together with the expression for the gaps $f_k-f_\star$ in \eqref{eq:shifted-notation}, this shows that the interpolation slacks $\islack_{i,j}(Y)$ for distinct $i,j\in\idxset$ and the upper-bound slack $\certgap(Y)$ are linear in $Y$.
\hypertarget{notation:nu}{Thus}
\begin{equation}\label{eq:certgap-linear}
  \certgap(G,F)=\tr(\Gamma G)+\nu^T F,
\end{equation}
where $\Gamma\in\symm^{|\idxset|}$ and $\nu=(\nu_k)_{k\in\idxset\setminus\{\star\}}\in\R^{|\idxset|-1}$.

\begin{lemma}[Existence of a certificate]\label{lem:common-cert}
Let $N\ge1$ and $w\ge0$ with $w\ne0$.
Assume that $0<q<1$ and $d\ge N+1$ for the distance criterion $\E_w^x$, and that $d\ge N+2$ and either $0<q<1$, or $q=0$ and $w_x>0$, for the function-value criterion $\E_w^f$.
Let $C$ be any optimal fixed-step method for this criterion.
There exist multipliers $\lambda_{i,j} \ge 0$ for each $i, j \in \idxset$ and a positive semidefinite matrix $S \in \symm^{|\idxset|}$ such that
\begin{equation}\label{eq:common-cert}
  \certgap(Y) =
    \sum_{i\ne j}\lambda_{i,j}\islack_{i,j}(Y)
    +\tr(SG)
  \qquad\text{for every pair } Y=(G,F)\in\symm^{|\idxset|}\times\R^{|\idxset|-1}.
\end{equation}
\end{lemma}
Writing $\lambda=(\lambda_{i,j})_{i\ne j}$, we call such a pair $(\lambda,S)$ a \emph{dual certificate}, or simply a \emph{certificate}, for $C$ and refer to \eqref{eq:common-cert} as the \emph{certificate identity}.
We call $\tr(SG)$ the \emph{sum-of-squares remainder}, as any factorization $S=\sum_k \xi_k\xi_k^T$ gives $\tr(SG)=\sum_k\norm{P\xi_k}^2$.
\Cref{app:certificate} obtains $(\lambda,S)$ as an optimal dual solution of a performance estimation problem, using exact interpolation and dual attainment.
Since both sides of the certificate identity~\eqref{eq:common-cert} are linear in $Y=(G,F)$ and agree for every $Y$, we may compare the coefficients of each entry of $G$ and each function value $\phi_k$ on the two sides, or substitute arbitrary values for $G$ and $F$.

\subsection{Complementary slackness on the sharp zero-chain}
\label{sec:comp-slack}
On the sharp zero-chain, the certificate of an optimal fixed-step method and the Gram representation of its iterates satisfy the complementary slackness conditions of the underlying primal-dual pair.

\begin{lemma}[Complementary slackness on the sharp zero-chain]\label{lem:comp-slack}
On the corresponding sharp zero-chain $W$, every optimal fixed-step method $C$ with certificate $(\lambda,S)$ satisfies the complementary slackness conditions
\begin{equation*}
 \lambda_{i,j}\islack_{i,j}(\YW)=0\quad(i\ne j),\qquad
 \operatorname{range}(S)\subseteq\ker\GW,
\end{equation*}
where $\YW=(\GW,\FW)$ is the Gram representation of the iterates of $C$ on $W$.
\end{lemma}

\begin{proof}
  By \cref{cor:terminal}, $C$ attains the minimax value on $W$ with $D_w=1$, so $\certgap(\YW)=0$.
  Since $\YW$ comes from a function in $\F_{q,1}$, every $\islack_{i,j}(\YW)$ is nonnegative by \eqref{eq:residual}, and $\GW\succeq0$.
  Thus every term on the right-hand side of \eqref{eq:common-cert} is nonnegative, and their sum is zero, so each term vanishes.
  Since~$S,\GW\succeq0$ and $\tr(S\GW)=0$ imply $S\GW=0$, $\operatorname{range}(S)\subseteq\ker\GW$.
\end{proof}

\begin{lemma}[Tight forward edges]\label{lem:forward-edges}
Let $(W,x_0)$ satisfy the construction and tightness conditions of \cref{def:star-chain}.
Suppose $0\le i<N$ and $x_i\in x_0+V_i$.
Set $h_i=h(x_i)$ and $n_i=(T(x_i)-h_i)/(1-q)$.
If $i<j\le N$ and $\ip{n_i}{\bar h_j}=\ip{n_i}{h_i}$, then $j=i+1$ and $h_i=\bar h_i$.
\end{lemma}

\begin{proof}
Write $h_i=\sum_{m\le i}\rho_{i,m}\bar h_m$ by \cref{prop:zero-chain}, and set $\chi_{i,j}=\ip{n_i}{\bar h_j}$.
Equation~\eqref{eq:chain-residual-differences} with $k=i$ and the tightness conditions give
\begin{equation}\label{eq:tight-edge-differences}
 \begin{aligned}
 (1-q)(\chi_{i,i}-\chi_{i,i+1})&=(1-\rho_{i,i})\ip{\bar d_i}{\Delta x},\\
 (1-q)(\chi_{i,j}-\chi_{i,j+1})&=\ip{\bar d_j}{\Delta x}>0\qquad(i<j<N).
 \end{aligned}
\end{equation}
If $\chi_{i,j}=\ip{n_i}{h_i}$ for $j>i$, these differences and the projection condition~\eqref{eq:projection-condition} give
\begin{equation*}
 \ip{n_i}{h_i}=\chi_{i,j}\le\chi_{i,i+1}\le\chi_{i,i}\le\ip{n_i}{h_i}.
\end{equation*}
The strict decrease after $i+1$ gives $j=i+1$, and $\chi_{i,i}=\chi_{i,i+1}$ gives $\rho_{i,i}=1$, so $h_i=\bar h_i$.
\end{proof}

\Cref{lem:comp-slack,lem:forward-edges} together restrict the positive interpolation multipliers and, for the distance criteria, the remainder matrix~$S$.

\begin{proposition}[Restrictions on the certificate]\label{prop:tight-edges}
On the corresponding sharp zero-chain $W$, every optimal fixed-step method $C$ with certificate $(\lambda,S)$ has the following properties, where $h_i$ and $\YW$ are the shifted gradients and the Gram representation of its iterates on $W$.
\begin{enumerate}
\item[(a)] If $\lambda_{i,j}>0$ for nonstar indices $i<j$, then $j=i+1$ and $h_i=\bar h_i$.
\item[(b)] For the distance criteria $\E^x_w$, $\lambda_{i,\star}>0$ implies $i=N-1$ and $h_i=\bar h_i$.
\item[(c)] For the distance criteria $\E^x_w$, we have $\GW\succ0$ and $S=0$.
\end{enumerate}
\end{proposition}
The certificate $(\lambda,S)$ depends only on $C$, and the shifted gradients $h_i$ depend on both $C$ and $W$, whereas the prescribed vectors $\bar h_i$ are the same for every method.
Thus, whenever $\lambda_{i,j}>0$ for a nonstar index $j>i$, or for $j=\star$ under the distance criteria, \cref{prop:tight-edges}(a) and~(b) fix $h_i$ independently of $C$.
\begin{proof}
By \cref{prop:sharp-data-main} for $q>0$ and by \cref{lem:coordinate-assumptions} for $q=0$, $(W,x_0)$ satisfies the construction and tightness conditions of \cref{def:star-chain}, so \cref{prop:zero-chain} gives $x_i\in x_0+V_i$.
Fix a nonstar index $i$ and define the scaled projection residual $n_i := (T(x_i)-h_i)/(1-q)$, where $h_i=h(x_i)=\Pi_{\mathcal K}(T(x_i))$ by~\eqref{eq:envelope-maximizer}.
On $W$, the shifted function $\phi$ is the maximization term in~\eqref{eq:envelope}, so with $h_\star=0$, substituting $\phi_i$ and $\phi_j$ into~\eqref{eq:residual} gives
\begin{equation}\label{eq:indicator-residual}
 \islack_{i,j}(\YW)=\ip{n_i}{h_i-h_j}
 \qquad(j\in\idxset\setminus\{i\}).
\end{equation}
Now let $j\in\idxset\setminus\{i\}$ satisfy $\lambda_{i,j}>0$.
By \cref{lem:comp-slack}, $\islack_{i,j}(\YW)=0$, and by the projection condition~\eqref{eq:projection-condition}, $\ip{n_i}{h-h_i}\le 0$ for every $h\in\mathcal K$.
Together with \eqref{eq:indicator-residual}, these give
\begin{equation*}
 \ip{n_i}{h_j}
 = \ip{n_i}{h_i}
 = \max_{h\in\mathcal K}\, \ip{n_i}{h}.
\end{equation*}
Thus $h_j$ lies in the face of $\mathcal K$ exposed by $n_i$.

For (a), \cref{cor:advance} gives a positive weight $\rho_{j,j}$ on $\bar h_j$ in the convex representation~\eqref{eq:advance} when $j<N$, and \cref{cor:terminal} gives $h_N=\bar h_N$ when $j=N$, so $\bar h_j$ also lies in this face.
For (b), set $j=\star$; for the distance criteria, $\bar h_N=0$ (\cref{tab:sharp-instances}), so $\bar h_N=h_\star$ lies in this face.
Applying \cref{lem:forward-edges} to these vertices gives (a) and (b).
\Cref{fig:star-chain} (right) illustrates the equality of the exposed values at the first two vertices.

For (c), \cref{cor:advance} and the zero-chain property give $u_i=g_i-q(x_i-x_0)\in V_{i+1}\setminus V_i$ for $0\le i<N$, so $u_0,\ldots,u_{N-1}$ form a basis of $V_N$.
Since the first minimum in~\eqref{eq:final-minima} is positive, $\Delta x\notin V_N$, so the columns of $P$ are linearly independent and $\GW=P^TP\succ0$.
The second conclusion of \cref{lem:comp-slack} now gives $\operatorname{range}(S)\subseteq\ker\GW=\{0\}$, hence $S=0$.
\end{proof}

\subsection[Coefficient identities for the certificate and the method]{Coefficient identities for the certificate and the method}
\label{sec:coefficient-identities}

To compare the coefficients of the function values $\phi_i$ in the certificate identity~\eqref{eq:common-cert}, we represent each positive multiplier $\lambda_{i,j}$ as flow on a directed edge $i\to j$ in a graph with node set $\idxset$.
The direction records the signs in the contribution $\lambda_{i,j}(\phi_i-\phi_j)$.
For comparison, \citet[Definition~1 and Table~1]{yoonTheoryCompositionDuality2026} use weighted undirected arc diagrams to encode the inequalities in convergence proofs of optimal vertex algorithms.

\begin{figure}[!ht]
  \centering
  \tikzset{
    certificate flow/.style={font=\small,baseline=0pt},
    vertex/.style={circle,draw,minimum size=8mm,inner sep=1pt},
    positive/.style={-{Stealth[length=4.5pt]},semithick},
    zero/.style={positive,dash pattern=on 3pt off 5pt}}
  \hbox to \linewidth{\hfil
    \begin{tikzpicture}[certificate flow]
      \node[vertex] (incoming) at (0,0) {$j$};
      \node[vertex] (balance) at (1.85,0) {$i$};
      \node[vertex] (outgoing) at (3.7,0) {$k$};
      \draw[positive] (incoming) -- (balance) node[midway,above] {$\lambda_{j,i}$};
      \draw[positive] (balance) -- (outgoing) node[midway,above] {$\lambda_{i,k}$};
      \node[below=5pt] at (incoming.south) {$\nu_j$};
      \node[below=5pt] at (balance.south) {$\nu_i$};
      \node[below=5pt] at (outgoing.south) {$\nu_k$};
    \end{tikzpicture}\hfil
    \begin{tikzpicture}[certificate flow]
      \node[vertex] (previous) at (0,0) {$i-1$};
      \node[vertex] (query) at (1.95,0) {$i$};
      \node[vertex] (successor) at (3.9,0) {$i+1$};
      \node[vertex] (later) at (5.85,0) {$i+2$};
      \node[vertex] (star) at (1.95,1.58) {$\star$};
      \draw[positive] (previous) -- (query);
      \draw[positive] (query) -- (successor) node[midway,above] {$\lambda_{i,i+1}$};
      \draw[positive] (successor) -- (later);
      \draw[positive] (star) -- (query) node[midway,left] {$\lambda_{\star,i}$};
      \draw[zero] (query) to[out=62,in=118,looseness=1.15] node[midway,above] {$\lambda_{i,i+2}=0$} (later);
      \draw[zero] (query) to[out=225,in=-45] node[midway,below] {$\lambda_{i,i-1}=0$} (previous);
    \end{tikzpicture}\hfil
    \begin{tikzpicture}[certificate flow]
      \draw[positive] (0.23,0.24) -- (1.03,0.24) node[right=3pt,inner sep=1pt] {$\lambda_{i,j}>0$};
      \draw[zero] (0.23,-0.24) -- (1.03,-0.24) node[right=3pt,inner sep=1pt] {$\lambda_{i,j}=0$};
    \end{tikzpicture}\hfil
  }
  \caption{Interpolation multipliers as flows on directed edges.
  (Left) Flows entering and leaving node $i$, with net outflow $\nu_i=\lambda_{i\to}-\lambda_{\to i}$.
  (Right) In the certificate of an optimal method, the flow on the edge from node $i$ to node $i+1$ is $\lambda_{i,i+1}=\lambda_{i\to}>0$ (\cref{sec:uniqueness}).
  Tightness on the sharp zero-chain gives $\lambda_{i,i+2}=0$ (\cref{prop:tight-edges}).}
  \label{fig:certificate-flow}
\end{figure}
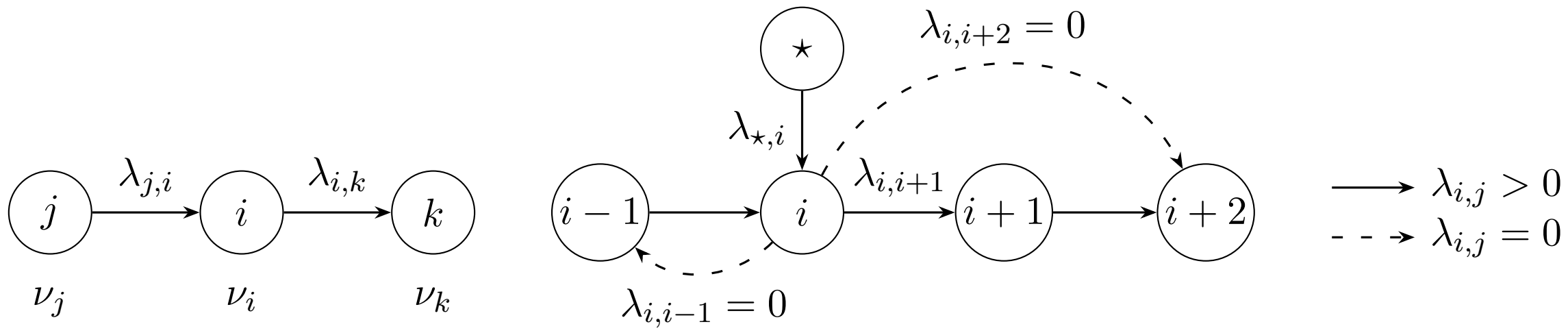

An edge $i\to j$ between nonstar indices is \emph{forward} if $i<j$ and \emph{reverse} if $i>j$.
The total flows leaving and entering node $i$ are, respectively,
\begin{equation*}
  \lambda_{i\to}:=\sum_{j\in\idxset\setminus\{i\}}\lambda_{i,j},\qquad
  \lambda_{\to i}:=\sum_{j\in\idxset\setminus\{i\}}\lambda_{j,i}.
\end{equation*}
Comparing the coefficients of $\phi_i$ in the certificate identity shows that the net outflow at each nonstar node $i$ equals $\nu_i$, the coefficient of $\phi_i$ in the upper-bound slack~\eqref{eq:certgap-linear}.
On the sharp zero-chain, \cref{prop:tight-edges} restricts which forward edges can carry flow.
See \cref{fig:certificate-flow}.

\hypertarget{notation:gram-coefficients}{The coefficient balances for $G$ use the entries of $S-\Gamma$}, with $\Gamma$ from~\eqref{eq:certgap-linear}.
In $S$ and $\Gamma$, a nonstar index $i$ labels the row and column for $u_i$.
The upper-bound slack~\eqref{eq:upper-bound-slack} depends on $J$ only through $x_N-x_\star=\Delta x-\sum_{j<N}J_{N,j}u_j$, so the output row of $J$ determines $\Gamma$.

\begin{lemma}[Coefficient balances]\label{lem:coefficient-balances}
  Let $C$ be an optimal fixed-step method with certificate $(\lambda,S)$ and oracle-vector array $J$.
  Suppose $i,j,k,m\in\idxset\setminus\{\star\}$.
  \begin{enumerate}
    \item[(a)] \emph{Function values.}
      For each nonstar index $i$, we have
      \begin{equation*}
        \lambda_{i\to}-\lambda_{\to i}=\nu_i.
      \end{equation*}

    \item[(b)] \emph{Diagonal entries of $G$.}
      For any $k$ such that $\lambda_{i,k}=0$ for every $i>k$, we have
      \begin{equation*}
        \begin{aligned}
          \lambda_{k\to}+\lambda_{\to k}&=2(1-q)(S_{k,k}-\Gamma_{k,k}),\\
          \lambda_{k\to}&=(1-q)(S_{k,k}-\Gamma_{k,k})+\tfrac12\nu_k.
        \end{aligned}
      \end{equation*}

    \item[(c)] \emph{Off-diagonal entries of $G$.}
      Suppose that $\lambda_{k,m}=0$ for all distinct $k,m$ with $m\ne k+1$.
      Then, for any $i,j$ with $j<i$,
      \begin{equation*}
        (\lambda_{i-1,i}+\lambda_{\star,i})J_{i,j}
        =\lambda_{i-1,i}J_{i-1,j}+\frac{\lambda_{i-1,i}}{1-q}\mathbf 1_{\{i=j+1\}}+2(S_{i,j}-\Gamma_{i,j}).
      \end{equation*}
  \end{enumerate}
\end{lemma}

\Cref{app:coefficient-balances} proves \cref{lem:coefficient-balances}.
In \cref{sec:uniqueness}, we combine these coefficient balances with the restrictions in \cref{prop:tight-edges} to show that each query $i$ sends all its outgoing flow along a single edge, to node $i+1$ or to $\star$.
This argument also verifies the hypotheses of \cref{lem:coefficient-balances}(b) and~(c) for every optimal fixed-step method.

\section{Uniqueness of the optimal fixed-step method}
\label{sec:uniqueness}

We now prove \cref{thm:main}, which establishes the unique optimality of \ITEMx$(w)$ and \ITEMwf$(w)$.
Since these methods attain the minimax values of $\E_w^x$ and $\E_w^f$, respectively (\cref{thm:itemx-optimal} and \eqref{eq:minimax-wf}), it suffices to show that all optimal fixed-step methods for each criterion have the same cumulative array.

\begin{proposition}[Uniqueness of the certificate and the method]\label{prop:uniqueness}
Let $N\ge1$, $0<q<1$, and $w\ge0$ with $w\ne0$.
Assume that $d\ge N+1$ for the distance criterion $\E_w^x$ and $d\ge N+2$ for the function-value criterion $\E_w^f$.
On the corresponding sharp zero-chain $W$, every optimal fixed-step method $C$ with certificate $(\lambda,S)$ and oracle-vector array $J$ has the following properties.
  \begin{enumerate}
  \item[(a)] \emph{Oracle vectors and certificate.}
    The method $C$ generates the prescribed oracle vectors, and the certificate $(\lambda,S)$ is unique, given by \eqref{eq:oracle-certificate-x} for $\E_w^x$ and \eqref{eq:oracle-certificate-wf} for $\E_w^f$.
  \item[(b)] \emph{Method coefficients.}
    The output row of $J$ gives the coordinates of $x_0-\bar x_N$ in the basis $\bar u_0,\ldots,\bar u_{N-1}$.
    This row and the certificate determine the remaining rows of $J$ by~\cref{lem:coefficient-balances}(c), so all optimal fixed-step methods have the same cumulative array.
  \end{enumerate}
\end{proposition}

\begin{proof}
\Cref{lem:distance-certificate,lem:wf-certificate} prove (a) for the distance and function-value criteria, respectively.
Working backward from the last query, we identify a positive multiplier on the edge from each query to the next node.
Tightness then determines the oracle vector at that query, and \cref{lem:coefficient-balances}(b) shows that the edge carries all the outflow from that query.
If (a) holds true, then $u_j=\bar u_j$ for $0\le j<N$, and \cref{cor:terminal} gives $x_N=\bar x_N$, so \cref{lem:output-coordinates} gives $J_{N,j}=\beta_j$ for $0\le j<N$.
For either criterion, the output row determines $\Gamma$ and the certificate determines $S$.
Since \eqref{eq:oracle-certificate-x} and~\eqref{eq:oracle-certificate-wf} give $\lambda_{i-1,i}+\lambda_{\star,i}=\alpha_i>0$ for $1\le i<N$, \cref{lem:coefficient-balances}(c) determines each query row from the preceding row.
Then taking $C = J (I - q J)^{-1}$ gives a unique cumulative array $C$, proving (b).
\end{proof}

\subsection{Distance criteria (\ITEMx)}
\label{sec:distance-uniqueness}

We first compute the total flow leaving $\idxset_{\le i}:=\{0,\ldots,i\}$ for $0\le i<N$, and then work backward from the last query.

\begin{definition}[Certificate parameters for \ITEMx]\label{def:certificate-parameters}
Consider a nonzero weight $w\ge0$ and $0<q<1$.
Let $\tau=\tau^x_w$ be the minimax value at $L=1$, let $A_i=A_i^x$ be the scalar sequence of \ITEMx from \cref{sec:itemx}, and put
\begin{equation}\label{eq:itemx-hat}
 \hat A_1=A_1-\frac{A_0}{2}+w_g,\qquad
 \hat A_{i+1}=A_{i+1}\quad(1\le i<N).
\end{equation}
Define, independently of the method,
\begin{equation*}
 \alpha_i=(1-q)\tau A_{i+1}\quad(-1\le i<N),\qquad
 \beta_i=\sqrt{\tau\hat A_{i+1}}\quad(0\le i<N).
\end{equation*}
On the sharp zero-chain, $\beta_0,\ldots,\beta_{N-1}$ are the coordinates of $x_0-\bar x_N$ in the basis $\bar u_0,\ldots,\bar u_{N-1}$ by~\eqref{eq:itemx-output-coordinates}.
Here $\alpha_{-1}=(1-q)\tau A_0=2\tau w_f$ is the net outflow $\nu_0$ at node~$0$.
\end{definition}

\begin{lemma}[Multipliers leaving $\idxset_{\le i}$]\label{lem:distance-cut}
Let $C$ be an optimal fixed-step method for $\E_w^x$ with certificate $(\lambda,S)$ and oracle-vector array $J$, and fix $0\le i<N$.
Suppose $S=0$, $J_{N,j}=\beta_j$ for $i<j<N$, and $\lambda_{j,k}=0$ whenever $i<j<N$ and $k\le i$.
Then
\begin{equation*}
 \sum_{k\in\idxset_{\le i}}\sum_{\ell\in\idxset\setminus\idxset_{\le i}}\lambda_{k,\ell}=\alpha_i.
\end{equation*}
\end{lemma}

\Cref{sec:distance} proves \cref{lem:distance-cut} by isolating the edges leaving $\idxset_{\le i}$ in the certificate identity.
The following lemma proves \cref{prop:uniqueness}(a) for the distance criterion.
\begin{lemma}[Distance certificate]\label{lem:distance-certificate}
Assume $L=1$, $N\ge1$, $d\ge N+1$, and the curvature and weight conditions of \cref{def:certificate-parameters}.
On the sharp zero-chain $W$ for $\E_w^x$, normalized to $D_w=1$, every optimal fixed-step method $C$ generates the prescribed oracle vectors $u_i=\bar u_i$ for $0\le i<N$, and every certificate $(\lambda,S)$ for $C$ satisfies
\begin{equation}\label{eq:oracle-certificate-x}
  \begin{gathered}
    S=0,\qquad
    \lambda_{i,i+1}=\alpha_i\quad(0\le i<N-1),\qquad
    \lambda_{N-1,\star}=\alpha_{N-1},\\
    \lambda_{\star,i}=\alpha_i-\alpha_{i-1}\quad(0\le i<N),
  \end{gathered}
\end{equation}
with all other certificate multipliers equal to zero.
\end{lemma}

\begin{proof}
By \cref{prop:tight-edges}(c), $S=0$, so \eqref{eq:certgap-common-x} gives $S_{i,i}-\Gamma_{i,i}=J_{N,i}^2-\tau w_g\mathbf 1_{\{i=0\}}$ for $0\le i<N$.

For $i=N-1,\ldots,0$, suppose that $u_j=\bar u_j$ and $J_{N,j}=\beta_j$ for all $i<j<N$.
Suppose also that each such $j$ sends all its outflow, of size $\alpha_j$, along $j\to j+1$ if $j<N-1$ and along $N-1\to\star$ if $j=N-1$.
These assumptions are vacuous at $i=N-1$.
No later query sends flow into $\idxset_{\le i}$, so \cref{lem:distance-cut} gives $\alpha_i>0$ as the sum of the multipliers leaving $\idxset_{\le i}$.
By \cref{prop:tight-edges}(a) and~(b), the only possible edge leaving $\idxset_{\le i}$ is $i\to i+1$ for $i<N-1$ and $N-1\to\star$ for $i=N-1$.
Its multiplier is therefore $\alpha_i$.

The positive multiplier on either edge gives $u_i=\bar u_i$ by \cref{prop:tight-edges}(a) or~(b), respectively.
The equality $x_N=\bar x_N$ from \cref{cor:terminal} then gives $J_{N,i}=\beta_i$ by \cref{lem:output-coordinates}.
There is no reverse inflow at $i$, so we can apply \cref{lem:coefficient-balances}(b) with $S_{i,i}-\Gamma_{i,i}=\beta_i^2-\tau w_g\mathbf 1_{\{i=0\}}$ and $\nu_i=2\tau w_f\mathbf 1_{\{i=0\}}$.
Using \eqref{eq:itemx-hat} and $A_0=2w_f/(1-q)$ gives total outflow $\alpha_i$, all on the edge leaving $\idxset_{\le i}$, so $\lambda_{i,k}=0$ for $k<i$.
This completes the induction.
By \cref{lem:coefficient-balances}(a), the only other multipliers are $\lambda_{\star,i}=\alpha_i-\alpha_{i-1}$.
\end{proof}

\subsection{Function-value criteria (\ITEMwf)}
\label{sec:wf}

We first characterize the multipliers incident to $\star$ and then work backward from the output node.

\begin{definition}[Certificate parameters for \ITEMwf]\label{def:certificate-parameters-wf}
Consider a nonzero weight $w\ge0$, with either $0<q<1$ or $q=0$ and $w_x>0$.
Let $\tau=\tau_w^f$ be the minimax value at $L=1$, and write $A_i=A_i^f$ as in \cref{sec:lower-wf}.
Independently of the method, define
\begin{equation*}
\begin{aligned}
 r^2     &= q+2(1-q)\tau\effw,\\
 \omega_i&= (1-q)\tau(A_{i+1}-A_i)/r^2 &&(0\le i\le N),\\
 \alpha_i&= (1-q)\tau A_{i+1}=A_{i+1}/A_{N+1} &&(-1\le i\le N).
\end{aligned}
\end{equation*}
Take $r>0$ and let $\beta_i$ be the coordinates of $x_0-\bar x_N$ in the basis $\bar u_0,\ldots,\bar u_{N-1}$, given by \eqref{eq:wf-coordinate} and \eqref{eq:wf-sharp-output}.
On the sharp zero-chain, $\omega_0,\ldots,\omega_N$ are the coordinates of $\Delta x$ in the basis $\bar u_0,\ldots,\bar u_N$.
As in \cref{def:certificate-parameters}, $\alpha_{-1}=(1-q)\tau A_0=2\tau w_f$ is the net outflow $\nu_0$ at node~$0$.
The chain ends at index $N$ with $\alpha_N=1$.
\end{definition}

\begin{lemma}[Multipliers at $\star$ for the function-value certificate]\label{lem:wf-star}
Assume the conditions of \cref{def:certificate-parameters-wf}.
On the sharp zero-chain $W$ for $\E_w^f$, every optimal fixed-step method $C$ with certificate $(\lambda,S)$ satisfies $\tr(SG)=\psi\bigl\|\Delta x-\sum_{i\le N}\omega'_iu_i\bigr\|^2$ for some scalar $\psi\ge0$ and
\begin{equation}\label{eq:wf-kernel}
 \lambda_{i,\star}=0\quad(0\le i\le N),\qquad
 2(1-q)\psi=r^2,\qquad
 \lambda_{\star,i}=r^2\omega'_i\quad(0\le i\le N),
\end{equation}
where $\omega'_0,\ldots,\omega'_N$ are the coordinates of $\Delta x$ in the basis formed by the oracle vectors $u_0,\ldots,u_N$ of $C$ on $W$ (\cref{cor:advance,cor:terminal}).
\end{lemma}

\Cref{sec:function} proves \cref{lem:wf-star} by analyzing the kernel of $\GW$ and matching coefficients in the certificate identity.
The following lemma proves \cref{prop:uniqueness}(a) for the function-value criterion.
\begin{lemma}[Function-value certificate]\label{lem:wf-certificate}
Assume $L=1$, $N\ge1$, $d\ge N+2$, and the curvature and weight conditions of \cref{def:certificate-parameters-wf}.
On the sharp zero-chain $W$ for $\E_w^f$, normalized to $D_w=1$, every optimal fixed-step method $C$ generates the prescribed oracle vectors $u_i=\bar u_i$ for $0\le i\le N$, and every certificate $(\lambda,S)$ for $C$ satisfies
\begin{equation}\label{eq:oracle-certificate-wf}
\begin{gathered}
 \lambda_{i,i+1}=\alpha_i\quad(0\le i<N),\qquad
 \lambda_{\star,i}=\alpha_i-\alpha_{i-1}\quad(0\le i\le N),\\
 \tr(SG)=\frac{r^2}{2(1-q)}\Bigl\|\Delta x-\sum_{i=0}^N\omega_iu_i\Bigr\|^2,
\end{gathered}
\end{equation}
with all other certificate multipliers equal to zero.
The remainder identity holds for every $P=(\Delta x,u_0,\ldots,u_N)$ with $G=P^TP$.
\end{lemma}

\begin{proof}
With $\omega'$ as in \cref{lem:wf-star}, we use the multipliers and remainder scale in \eqref{eq:wf-kernel}.
\Cref{cor:advance,cor:terminal} give a triangular basis $u_0,\ldots,u_N$ with $u_N=\bar u_N$, so comparing the last coordinates in the two expansions of $\Delta x$ gives $\omega'_N=\omega_N=1/r$ by \eqref{eq:wf-geometry-data}.
Since $x_N$ depends only on the first $N$ oracle vectors, \eqref{eq:certgap-common-wf} gives $\Gamma_{N,N}=0$, so $2(1-q)(S_{N,N}-\Gamma_{N,N})=r^2\omega_N^2=1$ and $\nu_N=-1$, and \cref{lem:coefficient-balances}(b) gives $\lambda_{N\to}=0$.

For $i=N-1,\ldots,0$, suppose that $u_j=\bar u_j$ and $\omega'_j=\omega_j$ for all $i<j\le N$.
Suppose also that each query $j$ with $i<j<N$ sends all its outflow, of size $\alpha_j$, along $j\to j+1$.
At $i=N-1$ this is the base case.
By \cref{lem:coefficient-balances}(a), the total inflow at $i+1$ is $\alpha_{i+1}$, using $\nu_{i+1}=0$ at a query and $\nu_N=-1$ with $\alpha_N=1$ at the output.
By the induction hypothesis, the zero outflow at $N$, and \cref{prop:tight-edges}(a), this inflow comes only from $i$ and $\star$, so \eqref{eq:wf-kernel} and $\omega'_{i+1}=\omega_{i+1}$ give
\begin{equation*}
 \lambda_{i,i+1}=\alpha_{i+1}-r^2\omega_{i+1}=\alpha_i>0 .
\end{equation*}

The positive multiplier on this edge gives $u_i=\bar u_i$ by \cref{prop:tight-edges}(a).
Comparing the two expansions of $\Delta x$ in coordinate $i$, as in the backward substitution of \cref{lem:output-coordinates}, gives $\omega'_i=\omega_i$.
Moreover, $qJ_{N,i}^2=q\beta_i^2$, by \cref{cor:terminal,lem:output-coordinates} for $q>0$ and trivially for $q=0$.
Hence \eqref{eq:wf-diagonal-balance} gives $2(1-q)(S_{i,i}-\Gamma_{i,i})=2\alpha_i-\nu_i$.
The same outflow restrictions exclude reverse inflow at $i$, so \cref{lem:coefficient-balances}(b) gives total outflow $\alpha_i$, all on $i\to i+1$.
This completes the induction.
With $\omega'=\omega$, \eqref{eq:wf-kernel} and \cref{def:certificate-parameters-wf} give $\lambda_{\star,i}=r^2\omega_i=\alpha_i-\alpha_{i-1}$ and the remainder in \eqref{eq:oracle-certificate-wf}.
\end{proof}

\paragraph{Smooth convex extension.}
For smooth convex functions, the same certificate argument applies to $\E_w^f$ whenever the initial distance has positive weight.

\begin{proposition}[Unique optimality of \ITEMwf for smooth convex functions]\label{prop:convex-wf}
Let $N\ge1$, $q=0$, and $w\ge0$ with $w_x>0$.
Write $A_i=A_i^f$ for the sequence in \eqref{eq:itemwf-convex-sequence}.
If $d\ge N+1$, the fixed-step minimax value of $\E_w^f$ is $L/A_{N+1}$, attained by \ITEMwf$(w)$, and this value also equals $\inf_{M\in\mathcal M}\E_w^f(M)$.
If $d\ge N+2$, then \ITEMwf$(w)$ is uniquely optimal among fixed-step methods.
At $w=(1,0,0)$ the method is \OGM.
\end{proposition}

\Cref{app:convex} proves \cref{prop:convex-wf}.
The argument does not extend to the remaining criteria at $\mu=0$: for the distance criteria $\E_w^x$ with every weight and the function-value criteria $\E_w^f$ with $w_x=0$, the fixed-step minimax values are $1/w_x$ and $L/(2w_f)$, possibly $+\infty$, and gradient descent with any constant step size in $(0,2/L)$ attains each finite value, so no fixed-step method is uniquely optimal (\cref{cv:prop:five}).

\section{Conclusion}
We constructed \ITEMx for smooth strongly convex minimization and showed that, in sufficiently high dimension, it is anytime optimal over all gradient-span methods for the final squared distance under every nonzero weight~$w\ge0$.
We also proved that \ITEMx and Drori's \ITEMwf are the unique optimal fixed-step methods for the distance and function-value criteria, respectively.
The uniqueness proof for each criterion uses exact interpolation and duality on a sharp zero-chain that forces a common output for all optimal gradient-span methods.

For the final squared gradient norm, the uniqueness of \OGMG, the Lemniscate method, and \ITEMGG among fixed-step methods \citep{grimmerMinimaxOptimalityUniqueness2026,vernimmenLimitedMemoryFirstOrderMethods2026} rests on lower bounds for each fixed coefficient array.
Whether these methods are exactly optimal remains open.
A zero-chain whose lower bound matches their fixed-step guarantees would settle it.
Since \OGMG and \ITEMGG are the H-duals of \OGM and \ITEM \citep{kimTimeReversedDissipationInduces2023,shuUnifiedTheoryHDuality2026}, H-duality may offer another route to transferring exact optimality from a method to its H-dual.

\section*{AI use statement}
Generative AI tools assisted with literature comparison, bibliography checks, revision of mathematical arguments, implementation of numerical verification scripts, and manuscript editing.
The associated checks include numerical tests of the identities in the appendices and comparisons of the worst-case bounds with performance estimation problems.
The authors have reviewed all AI-assisted work, verified the claims and references, and take responsibility for the final manuscript.

\clearpage
\appendix
\crefalias{section}{appendix}
\crefalias{subsection}{subappendix}

\section{Lower-bound instances}\label{sec:instances}

Fix $N\ge1$, $L>0$, $q=\mu/L\in[0,1)$, and a nonzero weight $w\ge0$.
We use the cumulative array $C$ in \eqref{eq:method}, the initial quantity $D_w$ in \eqref{eq:weighted-initial}, the displacement $\Delta x$ from \cref{sec:envelope}, and $\effw$ from \eqref{eq:itemx-constants}.
Set $A_0=2w_f/(1-q)$ for both lower bounds.

\begin{lemma}[Normalization]\label{lem:normalization}
For a fixed array $C$, let $\bar\E^x_w(C)$ and $\bar\E^f_w(C)$ be its worst-case ratios with $L=1$ and $\mu=q$.
Then $\E^x_w(C)=\bar\E^x_w(C)$ and $\E^f_w(C)=L\bar\E^f_w(C)$.
In either supremum over instances with $D_w>0$, it suffices to consider $D_w=1$.
\end{lemma}

\begin{proof}
For $\alpha,\beta>0$, set $\hat f(x)=\alpha f(x/\beta)$ and $\hat x_0=\beta x_0$.
The function $\hat f$ is $(\alpha L/\beta^2)$-smooth and $(\alpha\mu/\beta^2)$-strongly convex.
The chain rule gives $\nabla\hat f(\beta x)=(\alpha/\beta)\nabla f(x)$, so $\nabla\hat f(\beta x)/(\alpha L/\beta^2)=\beta\nabla f(x)/L$.
The fixed-step update~\eqref{eq:method} with the same array $C$ then gives $\hat x_i=\beta x_i$ for $0\le i\le N$ by induction.
Since $\hat x_\star=\beta x_\star$ and function-value gaps scale by $\alpha$, both $D_w$ and the final squared distance scale by $\beta^2$.
Thus the distance ratio is invariant and the function-value ratio scales by $\alpha/\beta^2$.
Taking $(\alpha,\beta)=(1/L,1)$ maps the instances bijectively to those with $L=1$ and $\mu=q$, giving the claimed identities for the suprema.
Taking $(\alpha,\beta)=(D_w^{-1},D_w^{-1/2})$ gives $\hat D_w=1$ and preserves the class and both ratios.
\end{proof}

We use $L=1$ in the chain and certificate calculations below, which loses no generality by \cref{lem:normalization}, and we scale each chain to $D_w=1$.

\subsection{Zero-chain construction}\label{app:star-chains}
Throughout this subsection, $(W,x_0)$, $V_k$, $\mathcal K_k$, $\mathcal K$, $\bar h_i$, and $\bar d_i$ are determined by the parameters $(\Delta x,\bar u_0,\ldots,\bar u_N)$ as in \cref{def:star-chain}.
For a closed convex set $\mathcal C$ and a point $y$, a point $z\in\mathcal C$ equals $\Pi_{\mathcal C}(y)$ if and only if it satisfies the projection condition
\begin{equation}\label{eq:projection-condition}
 \ip{y-z}{h-z}\le0\qquad(h\in\mathcal C).
\end{equation}
\begin{proof}[Proof of \cref{prop:zero-chain}]
Fix $0\le k<N$ and $x\in x_0+V_k$.
Let $\hat h=\Pi_{\mathcal K_k}(T(x))$ and $n=T(x)-\hat h$.
Since $\bar u_0,\ldots,\bar u_k$ are linearly independent, the points $\bar h_0,\ldots,\bar h_k$ are affinely independent, so $\hat h$ has a unique convex representation $\hat h=\sum_{j=0}^k\rho_j\bar h_j$.
The projection condition \eqref{eq:projection-condition} gives $\ip{n}{h-\hat h}\le0$ for every $h\in\mathcal K_k$.
We show that $h(x)=\hat h$ by extending this inequality to $\bar h_{k+1},\ldots,\bar h_N$ and then to the origin.

Since $T(x)=(1-q)(x-x_\star)$ and $\bar h_j=\bar u_j-q\Delta x$, we have $n=(1-q)(x-x_0)+\Delta x-\sum_{j=0}^k\rho_j\bar u_j$.
Since $x-x_0\in V_k$, (S1) gives
\begin{equation}\label{eq:chain-residual-differences}
 \ip{n}{\bar d_i}=\ip{\bar d_i}{\Delta x}-\mathbf1_{\{i=k\}}\rho_k\ip{\bar d_i}{\bar u_k}
 \qquad(k\le i<N).
\end{equation}
By (S2), (S3), and $0\le\rho_k\le1$, these inner products are nonnegative.
Thus,
\begin{equation*}
 \ip{n}{\bar h_\ell-\hat h}
 =\ip{n}{\bar h_k-\hat h}-\sum_{i=k}^{\ell-1}\ip{n}{\bar d_i}\le0,
 \qquad (k < \ell \le N).
\end{equation*}
By convexity, $\ip{n}{h-\hat h}\le0$ for every $h\in\mathcal K_N$.

If $0\in\mathcal K_N$, then $\mathcal K=\mathcal K_N$.
Otherwise, take $p$ from (R).
Since $x-x_0\in V_k\subseteq V_{N-1}$ and $\sum_j\rho_j=1$, (R) gives $\ip{n}{p}=\sum_{j=0}^k\rho_j\ip{p}{\Delta x-\bar u_j}\ge0$.
Also $\ip{n}{p-\hat h}\le0$ because $p\in\mathcal K_N$.
Hence $\ip{n}{-\hat h}=\ip{n}{p-\hat h}-\ip{n}{p}\le0$.
In either case, by convexity, the projection condition \eqref{eq:projection-condition} holds on $\mathcal K=\conv(\mathcal K_N\cup\{0\})$, so \eqref{eq:envelope-maximizer} gives $h(x)=\hat h\in\mathcal K_k$.

Substituting $h(x)=\hat h$ into the gradient formula gives
\begin{equation*}
 \nabla W(x)=q(x-x_0)+\sum_{j=0}^k\rho_j\bar u_j\in V_{k+1}.
\end{equation*}
Since $0\le k<N$ and $x\in x_0+V_k$ were arbitrary, $W$ satisfies the zero-chain property.
The vectors $x-x_0$ and $\bar u_j$ for $j<k$ lie in $V_k$, so $\nabla W(x)-\rho_k\bar u_k\in V_k$.
Since $\bar u_k\notin V_k$ by linear independence, $\nabla W(x)\notin V_k$ if and only if $\rho_k>0$.
\end{proof}

For both lower bounds, we set $x_\star=0$ and work in an orthonormal basis $\mathbf e_0,\ldots,\mathbf e_N$.
Write $(\Delta x)_i=\ip{\Delta x}{\mathbf e_i}$ for the coordinates of $\Delta x=x_0$.

\begin{lemma}[Zero-chain assumptions in coordinates]\label{lem:coordinate-assumptions}
Suppose that $(\Delta x)_i>0$ for $0\le i\le N$.
Let the scalars $\delta_i>0$ and $\gamma_i$, with $q\delta_i<\gamma_i<(\Delta x)_i$ for $0\le i<N$, satisfy
\begin{equation}\label{eq:geometric-recurrence}
 \gamma_{i+1}(\Delta x)_{i+1}=(\gamma_i-q\delta_i)\bigl((\Delta x)_i-\gamma_i\bigr)\qquad(0\le i<N),
\end{equation}
and parametrize $\bar u_i$ by
\begin{equation}\label{eq:coordinate-oracle-vectors}
 \bar u_i=q\sum_{j<i}\delta_j\mathbf e_j+\gamma_i\mathbf e_i\qquad(0\le i\le N).
\end{equation}
Then the vectors $\bar u_i$ are linearly independent, the points $\bar h_i$ are affinely independent, and $V_k=\spanop\{\mathbf e_0,\ldots,\mathbf e_{k-1}\}$.
If, in addition, $0\in\mathcal K_N$ or $\mathcal K_N$ contains a positive multiple of $\mathbf e_N$, then these parameters satisfy the assumptions of \cref{def:star-chain} and the tightness conditions.
In that case, at $L=1$,
\begin{equation}\label{eq:coordinate-budget}
 D_w=\effw\norm{\Delta x}^2+A_0(\Delta x)_0\gamma_0+(w_g-A_0/2)\gamma_0^2 .
\end{equation}
\end{lemma}
\begin{proof}
Since $\delta_i>0$ and $(\Delta x)_i>0$, the bounds on $\gamma_i$ and \eqref{eq:geometric-recurrence} give $\gamma_i>0$ for $0\le i\le N$.
These nonzero diagonal coordinates give the first claim.
Equation~\eqref{eq:coordinate-oracle-vectors} gives $\bar d_i\perp V_i$ and $\ip{\bar d_i}{\Delta x}=\ip{\bar d_i}{\bar u_i}=(\gamma_i-q\delta_i)\gamma_i>0$ by \eqref{eq:geometric-recurrence}.
These identities give (S1)--(S3) and the tightness conditions.
When $0\notin\mathcal K_N$, the positive multiple of $\mathbf e_N$ is orthogonal to $V_N$ and has positive inner product with $\Delta x$, giving (R).
Then \cref{prop:zero-chain} gives $h(x_0)=\bar h_0$ and $\nabla W(x_0)=\bar u_0=\gamma_0\mathbf e_0$.
Evaluating \eqref{eq:envelope} at $x_0$ gives $2(1-q)W(x_0)=2(\Delta x)_0\gamma_0-\gamma_0^2-q\norm{\Delta x}^2$, and substituting into \eqref{eq:weighted-initial} gives \eqref{eq:coordinate-budget}.
\end{proof}

\subsection{Distance lower bound}\label{sec:lower-distance}
Assume $0<q<1$.
Set $(\Delta x)_i=\delta_i$ and $\gamma_i=s_i\delta_i$ for $0\le i\le N$.
Let $s_0,\ldots,s_{N-1}\in(q,1)$ and $s_N\ge q$.
The geometric recurrence \eqref{eq:geometric-recurrence} becomes
\begin{equation}\label{eq:distance-chain}
 s_{i+1}\delta_{i+1}^2=(1-s_i)(s_i-q)\delta_i^2
 \qquad (0\le i<N).
\end{equation}
Given $\delta_0>0$, this recurrence determines the remaining $\delta_i$.
Here $\bar h_N=(s_N-q)\delta_N\mathbf e_N$, so $0\in\mathcal K_N$ if $s_N=q$ and $\mathcal K_N$ contains a positive multiple of $\mathbf e_N$ if $s_N>q$.
Since $q<s_i<1$ gives $q\delta_i<\gamma_i<(\Delta x)_i$, \cref{lem:coordinate-assumptions} applies.
By \eqref{eq:coordinate-budget} with $(\Delta x)_i=\delta_i$ and $\gamma_0=s_0\delta_0$,
\begin{equation}\label{eq:distance-budget}
 D_w=\left[A_0s_0+\effw+(w_g-A_0/2)s_0^2\right]\delta_0^2
        +\effw\sum_{i=1}^N\delta_i^2 .
\end{equation}

Let $B_i$ be the sum of the terms of \eqref{eq:distance-budget} through coordinate $i$.
By \eqref{eq:distance-chain}, $s_N\delta_N^2$ does not depend on $s_N$, so $D_w/\delta_N^2=s_NB_{N-1}/(s_N\delta_N^2)+\effw$ increases with $s_N$.
Since $s_N=q$ thus maximizes the lower bound $\delta_N^2/D_w$, we take $s_N=q$, so that $\bar u_N=q\Delta x$ and $\bar h_N=0$.
Maximizing the lower bound then amounts to minimizing $D_w/\delta_N^2=qB_{N-1}/(s_N\delta_N^2)+\effw$ over $s_0,\ldots,s_{N-1}$.
Define
\begin{equation*}
 A_{i+1}=\inf_{s_0,\ldots,s_i\in(q,1)}\frac{B_i}{s_{i+1}\delta_{i+1}^2}
 \qquad (0\le i<N).
\end{equation*}
By \eqref{eq:distance-chain}, the ratio in the infimum depends only on $s_0,\ldots,s_i$.
For $i\ge1$, $B_i=B_{i-1}+\effw\delta_i^2$, so at fixed $s_i$ the ratio is affine in $B_{i-1}/(s_i\delta_i^2)$ with positive slope $s_i/((1-s_i)(s_i-q))$.
Taking the infimum over $s_0,\ldots,s_{i-1}$ therefore replaces that ratio by $A_i$.
Using $B_0$ from \eqref{eq:distance-budget} at $i=0$, we obtain $A_{i+1}=\inf_{q<s<1}\Phi_i(s)$, where
\begin{equation*}
 \Phi_i(s)=\frac{A_is+\effw+(w_g-A_0/2)\mathbf1_{\{i=0\}}s^2}{(1-s)(s-q)}
 \qquad(q<s<1).
\end{equation*}

\begin{lemma}[The \ITEMx scalar recurrence]\label{item:lem:seq}
For $0\le i<N$, $\Phi_i$ attains its infimum at a unique $s_i\in(q,1)$, and $A_{i+1}>A_i\ge0$ and $qA_{i+1}+\effw>0$.
These scalars satisfy
\begin{equation}\label{eq:distance-scalars}
 \hat A_{i+1}=A_{i+1}+(w_g-A_0/2)\mathbf1_{\{i=0\}},\quad
 \hat A_{i+1}s_i^2=qA_{i+1}+\effw,\quad
 2\hat A_{i+1}s_i=(1+q)A_{i+1}-A_i,
\end{equation}
with $\hat A_{i+1}>0$, and the initial values are
\begin{equation}\label{eq:itemx-initialization}
 s_0=\frac{qc_1+c_q}{c_1+c_q},\qquad
 A_1=\frac{(c_1+c_q)^2}{(1-q)^2}+\frac{A_0}{2}-w_g
     =\frac{2(w_x+w_f+qw_g+c_1c_q)}{(1-q)^2}.
\end{equation}
For $1\le i<N$, the closed-form recursion is \eqref{eq:itemx-closed}, and
\begin{equation}\label{eq:I3}
 \begin{aligned}
  \sqrt{qA_{i+1}+\effw}-\sqrt{qA_i+\effw}&=q\sqrt{A_{i+1}},\\
  (1-q)\sqrt{A_{i+1}}&=\sqrt{A_i+\effw}+\sqrt{qA_i+\effw}.
 \end{aligned}
\end{equation}
\end{lemma}
\begin{proof}
We argue by induction on $i$.
With $c_1$ and $c_q$ from \eqref{eq:itemx-constants}, the numerator of $\Phi_0$ takes the positive values $c_q^2=w_x+qw_f+q^2w_g$ and $c_1^2=w_x+w_f+w_g$ at $s=q$ and $s=1$.
For $i\ge1$, the endpoint values are $qA_i+\effw$ and $A_i+\effw$, positive by the preceding step.
Hence $\Phi_i$ diverges at both endpoints and attains its minimum at an interior point $s_i$.
The numerator minus $A_{i+1}$ times the denominator is a polynomial of degree at most two, nonnegative on $(q,1)$, with an interior double root at $s_i$.
Its positive endpoint values give the representation $\hat A_{i+1}(s-s_i)^2$ with $\hat A_{i+1}>0$, so the minimizer is unique.
Comparing coefficients gives \eqref{eq:distance-scalars}, and its second identity gives $qA_{i+1}+\effw>0$.
At $i=0$, evaluating the representation at $s=q$ and $s=1$ gives $(s_0-q)\sqrt{\hat A_1}=c_q$ and $(1-s_0)\sqrt{\hat A_1}=c_1$, hence \eqref{eq:itemx-initialization}.
The numerator of $\Phi_0$ exceeds $A_0(1-s)(s-q)$ by $w_x+w_gs^2+w_f((s-q)^2+q(1-q))/(1-q)>0$, so $A_1>A_0$.
For $i\ge1$, $A_is+\effw-A_i(1-s)(s-q)=qA_i+\effw+A_is(s-q)>0$, so $A_{i+1}>A_i$.

For $i\ge1$, set $a=\sqrt{A_i+\effw}$ and $b=\sqrt{qA_i+\effw}$.
Since $\hat A_{i+1}=A_{i+1}$, evaluating the representation at $s=q$ and $s=1$ gives $(s_i-q)\sqrt{A_{i+1}}=b$ and $(1-s_i)\sqrt{A_{i+1}}=a$.
Adding them and using \eqref{eq:distance-scalars} gives \eqref{eq:I3}.
The ratio $s_i=(qa+b)/(a+b)$ equals $(ab-\effw)/A_i$ since $(a^2-b^2)/(1-q)=A_i$ and $(b^2-qa^2)/(1-q)=\effw$.
The third identity in \eqref{eq:distance-scalars} gives $A_{i+1}=A_i/(1+q-2s_i)$.
\end{proof}

The same coefficients $A_k$ enter the Lyapunov function \eqref{eq:itemx-lyapunov-main}.

\begin{proposition}[Restricted minimum on the distance chain]\label{prop:distance-minimum}
Use the minimizing ratios $s_0,\ldots,s_{N-1}$ of \cref{item:lem:seq} and $s_N=q$, and fix the common scale by $D_w=1$.
Then the closest point to $0$ in $\Delta x+V_N$ is $\bar x_N=\delta_N\mathbf e_N$, and
\begin{equation}\label{eq:lower-value-distance}
 \min_{x\in\Delta x+V_N}\norm{x}^2=\tau=\frac{1}{qA_N+\effw}.
\end{equation}
Every point of $\Delta x+V_{N-1}$ has squared norm strictly larger than $\tau$.
\end{proposition}
\begin{proof}
Since $V_N=\spanop\{\mathbf e_0,\ldots,\mathbf e_{N-1}\}$, the closest point in $\Delta x+V_N$ to $0$ is $\bar x_N=\delta_N\mathbf e_N$, and every point of $\Delta x+V_{N-1}$ has squared norm at least $\delta_{N-1}^2+\delta_N^2$.
For the minimizing ratios, $B_{N-1}=A_Ns_N\delta_N^2$.
Since $s_N=q$, the final step gives $D_w=B_N=(qA_N+\effw)\delta_N^2$.
Setting $D_w=1$ gives $\delta_N^2=(qA_N+\effw)^{-1}$, which yields \eqref{eq:lower-value-distance}.
\end{proof}

For $d\ge2N+1$, the next proposition extends the lower bound from \cref{prop:distance-minimum} to deterministic first-order methods.

\begin{proposition}[Deterministic oracle lower bound for distance]\label{prop:deterministic-distance}
Suppose $0<q<1$ and $d\ge2N+1$.
Every deterministic first-order method using at most $N$ oracle calls has an instance with $D_w=1$ and final squared distance at least \eqref{eq:lower-value-distance}.
\end{proposition}
\begin{proof}
We embed the distance zero-chain in $\R^d$ through an isometry $U:\R^{N+1}\to\R^d$, and the proof determines $U$ adaptively as the method queries the oracle, following the resisting oracle of \citet[Lemma~3.2]{droriExactOracleComplexity2026}.
Recall that $U\mathbf e_j$ is the $j$-th column of $U$; we choose $U\mathbf e_k$ at oracle call $k$ for $0\le k<N$, and $U\mathbf e_N$ after the method returns its output.
Let $W$ be the normalized instance above, with minimizer $0$, starting point $\Delta x$, and last coordinate $\delta_N>0$ satisfying $\delta_N^2=\tau$.
For the method's starting point $x_0\in\R^d$, define
\begin{equation*}
 f_U(x)=L W\bigl(\Delta x+U^T(x-x_0)\bigr)
          +\frac{\mu}{2}\norm{(I-UU^T)(x-x_0)}^2.
\end{equation*}
Splitting $\R^d=\operatorname{range}U\oplus(\operatorname{range}U)^\perp$ in \eqref{eq:envelope} shows $f_U=LW_{q,U\mathcal K}$ with minimizer $x_\star=x_0-U\Delta x$, so $f_U\in\F_{\mu,L}(\R^d)$.
The initial distance is $\norm{\Delta x}$, the initial function gap is $LW(\Delta x)$, and the initial gradient norm is $L\norm{\nabla W(\Delta x)}$, so $D_w=1$ for every $U$.

Fix a deterministic method and pad any run that stops early with queries at $x_0$, keeping its output.
Let $\tilde x_k$ be the displacement from $x_0$ to the query point at call $k$, with $0\le k<N$.
Choose $U\mathbf e_k$ to be a unit vector orthogonal to $U\mathbf e_0,\ldots,U\mathbf e_{k-1}$ and $\tilde x_0,\ldots,\tilde x_k$, which imposes at most $2k+1$ conditions.
For any later columns orthogonal to $\tilde x_k$, the vectors $y_k=\Delta x+U^T\tilde x_k\in \Delta x+V_k$ and $z_k=(I-UU^T)\tilde x_k$ depend only on $U\mathbf e_0,\ldots,U\mathbf e_{k-1}$.
At the query point $x_0+\tilde x_k$, the function value and gradient are
\begin{align*}
  f_U (x_0 + \tilde x_k) &= 
    L W (y_k) + \frac{\mu}{2} \norm{z_k}^2,
  &\nabla f_U (x_0 + \tilde x_k) &=
    L U \nabla W (y_k) + \mu z_k.
\end{align*}
By \cref{prop:zero-chain}, $\nabla W(y_k)\in V_{k+1}$, so both quantities depend only on $U\mathbf e_0,\ldots,U\mathbf e_k$.

After the method returns $x_N$, choose the last unit column $U\mathbf e_N$ orthogonal to the first $N$ columns and all $N$ query displacements.
There are at most $2N$ conditions, so $d\ge 2N+1$ leaves a direction for $U\mathbf e_N$.
Choose its sign so that $\ip{U\mathbf e_N}{x_N-x_0}\ge 0$.
Both signs preserve all queried function values and gradients, so the method returns $x_N$ on $f_U$.
Since $\ip{U\mathbf e_N}{U\Delta x}=\delta_N$, we obtain $\norm{x_N-x_\star}^2 \ge \bigl(\ip{U\mathbf e_N}{x_N-x_0}+\delta_N\bigr)^2 \ge \delta_N^2=\tau$.
\end{proof}

\begin{remark}[Connections with known zero-chains for pure weights]
For $w=(0,0,1)$ (corresponding to~$\E_g^x$), \eqref{eq:itemx-initialization} and \eqref{eq:itemx-closed} give $s_0=2q/(1+q)$ and $s_i=\sqrt q$ for $1\le i<N$.
The coordinates $(\eta_i^{\mathrm V},a_i^{\mathrm V})$ in \citet[Section~4.4]{vernimmenLimitedMemoryFirstOrderMethods2026} have these ratios $a_i^{\mathrm V}/\eta_i^{\mathrm V}=s_i$, including $s_N=q$, the same recurrence \eqref{eq:distance-chain}, and the initial gradient scale $\gamma_0=1$, so $\delta_i=\eta_i^{\mathrm V}$, $\gamma_i=a_i^{\mathrm V}$, and $W(x)=F(x-\Delta x)$ for their lower-bound function $F$.
For $w=(1,0,0)$ (corresponding to~$\E_x^x$), the squared ratios $q^2/(q-\lambda_{i+1}^2)$ of the worst-case function in \citet[Appendix~C]{droriOracleComplexitySmooth2022} equal $q+1/A_{i+1}=s_i^2$ by $\lambda_{i+1}^2=q/(1+qA_{i+1})$ \citep[Section~2.3]{taylorOptimalGradientMethod2023} and \eqref{eq:distance-scalars}, and the same comparison identifies the two chains.
\end{remark}

\subsection{Function-value lower bound}\label{sec:lower-wf}
Take either $0<q<1$ or $q=0$ with $w_x>0$.
We parametrize the hard instance of \citet[Section~5.2]{droriExactOracleComplexity2026} as in \eqref{eq:coordinate-oracle-vectors} (\cref{lem:wf-chain}) and compute its restricted minimum and the shifted gradient of every restricted minimizer (\cref{prop:wf-minimum}).

We seek a chain whose restricted minimizer $\bar x_N$ satisfies $D_w=(1-q)\kappa W(\bar x_N)$ for a scalar $\kappa>0$, which is \eqref{eq:wf-target} below.
After scaling to $D_w=1$, this gives the restricted minimum $1/((1-q)\kappa)$.
Expanding this identity introduces the term $q\kappa\norm{\bar x_N}^2$ into the expansion of $D_w$, so the coordinate equations depend on the unknown $\kappa$.
We start at the last coordinate with fixed $\kappa$ and work backward.
Matching the coordinate-$0$ terms of $D_w$ then determines~$\kappa$.

Let $\kappa>0$ satisfy $0<q+2\effw/\kappa<1$, and set $r=\sqrt{q+2\effw/\kappa}$, $\alpha_{N-1}=1-r$, and $b_{N-1}=1$.
For $i=N-1,\ldots,0$, compute $P_i$ and the positive root $\ell_i$ from
\begin{equation}\label{eq:wf-ratio}
 P_i=r^2-q(1-\alpha_i)^2,\qquad
 P_i\ell_i^2=2\alpha_i-q\alpha_i^2+\frac{2w_g-A_0}{\kappa}\mathbf1_{\{i=0\}}.
\end{equation}
A step is defined when $P_i>0$ and the right-hand side of the equation for $P_i\ell_i^2$ is positive.
Then update $\alpha_{i-1}$ and $b_{i-1}$ by
\begin{subequations}\label{eq:wf-backward}
\begin{align}
 \alpha_{i-1}&=\alpha_i+q(1-\alpha_i)\alpha_i-P_i\ell_i,\label{eq:wf-alpha-backward}\\
 b_{i-1}&=b_i\bigl(1-q[\alpha_i+(1-\alpha_i)\ell_i]\bigr).\label{eq:wf-b-backward}
\end{align}
\end{subequations}
The backward sequence for $\kappa$ is \emph{ordered} if all $N$ steps are defined, $0<\alpha_0<\cdots<\alpha_{N-1}<1$, and $b_i>0$ for $0\le i<N$.
Choose $\kappa$ with an ordered backward sequence that satisfies the boundary condition $\kappa\alpha_{-1}=A_0$ with $\ell_0>1$.
\Cref{lem:wf-scalars} proves existence, and \cref{sec:function} proves uniqueness.
Existence for $q>0$ is the one step of the function-value analysis that we take from \citet{droriExactOracleComplexity2026} without proof; the lower bound, the certificate, and the uniqueness of $\kappa$ are proved below.

The proof of \cref{prop:wf-minimum} uses \eqref{eq:wf-ratio} and \eqref{eq:wf-alpha-backward} to match the coefficients in the identity~\eqref{eq:wf-budget}.
In \cref{lem:wf-chain}, \eqref{eq:wf-b-backward} gives $b_{i-1}/b_i=(\gamma_i-q\delta_i)/\gamma_i$.

Set $\alpha_N=1$ and define the scalars in \cref{alg:itemwf} by
\begin{equation}\label{eq:wf-algorithm-scalars}
 A_{i+1}=\kappa\alpha_i\quad(0\le i\le N),\qquad
 \sigma_{i+1}=\sqrt{\kappa P_i},\quad
 \zeta_{i+1}=\sigma_{i+1}\ell_i\quad(0\le i<N).
\end{equation}
Since $\alpha_N=1$, this gives $A_{N+1}=\kappa$.
Let $w_\Sigma=w_x+w_f+w_g=c_1^2$, with $c_1$ from \eqref{eq:itemx-constants}.

\begin{lemma}[The \ITEMwf scalar recurrence]\label{lem:wf-scalars}
There is a $\kappa>0$ whose backward sequence is ordered and satisfies the boundary condition with $\ell_0>1$.
For this $\kappa$,
\begin{equation}\label{eq:wf-boundary-sign}
 \sigma_1(\ell_0-1)=\sqrt{2w_\Sigma},\qquad
 (1-q)A_1=2(w_x+w_f)+\sigma_1\sqrt{2w_\Sigma}.
\end{equation}
Moreover, $\ell_i>1$ for $0\le i<N$, $b_{-1}>0$, and
\begin{equation}\label{eq:wf-invariant}
 P_i=(1-q)r^2b_i^2\qquad(0\le i<N).
\end{equation}
\end{lemma}
\begin{proof}
The identity \eqref{eq:wf-invariant} holds at $N-1$ and propagates by \eqref{eq:wf-backward} since $(1-q\alpha_i)^2+qP_i\ell_i^2=1$ for $i\ge1$.
For $q>0$, take the risk coefficient $\eta^{\mathrm D}$ from \citet[Proposition~4.7]{droriExactOracleComplexity2026} for the weights $w/w_\Sigma$ and set $\kappa=2w_\Sigma/((1-q)\eta^{\mathrm D})$.
In our normalization, this gives $\eta^{\mathrm D}=2w_\Sigma\tau$, where $\tau$ is the function-value lower bound in \eqref{eq:lower-value-wf}.
Under the correspondence $a_{i+1}^{\mathrm D}=1-\alpha_i$, $b_{i+1}^{\mathrm D}=\sqrt{P_i}=b_N^{\mathrm D}b_i$, and $c_{i+1}^{\mathrm D}=\sqrt{P_i}\ell_i$, the ordered backward sequence and boundary update in equations~(2.6) and~(4.7) of that paper give \eqref{eq:wf-backward}.
At the matching root, equations~(4.8a) and~(4.6) there give $\alpha_{-1}=1-a_0^{\mathrm D}=\eta^{\mathrm D}w_f/w_\Sigma=A_0/\kappa$ and $\ell_0>1$, respectively.
For $q=0$ with $w_x>0$, the positive roots in \eqref{eq:itemwf-convex-sequence} give $0\le A_0<A_1<\cdots<A_{N+1}=\kappa$, and taking $b_i=1$ and $\ell_i=(A_{i+1}-A_i)/(2w_x)$ satisfies \eqref{eq:wf-ratio} and \eqref{eq:wf-backward}, with $\ell_0>1$ and $r=1-A_N/\kappa\in(0,1)$.

It remains to prove \eqref{eq:wf-boundary-sign}, $\ell_i>1$, and $b_{-1}>0$.
For an ordered sequence, \eqref{eq:wf-invariant} gives $\sigma_{i+1}=\sqrt{(1-q)\kappa}\,r b_i>0$.
With $\alpha_{-1}=A_0/\kappa$, \eqref{eq:wf-ratio} and \eqref{eq:wf-alpha-backward} give $\kappa P_0(\ell_0-1)^2=2w_\Sigma$, and since $\sigma_1>0$, the condition $\ell_0>1$ gives the first identity in \eqref{eq:wf-boundary-sign}.
Given the first identity, $\alpha_{-1}=A_0/\kappa$ is equivalent to the second.
The second identity in \eqref{eq:wf-boundary-sign} gives $\alpha_0>\alpha_{-1}$ and $(1-q)A_1>\effw$.
For $1\le i<N$, \eqref{eq:wf-ratio} gives $\kappa P_i(\ell_i^2-1)=2((1-q)A_{i+1}-\effw)>0$.
Together with $\ell_0>1$ this proves $\ell_i>1$ at every index.
Define $\sigma_0=\sqrt{(1-q)\kappa}\,r b_{-1}$.
The step $i=0$ of \eqref{eq:wf-b-backward} gives $\sigma_0=(1-q)\sigma_1-q(1-\alpha_0)\sqrt{2w_\Sigma}$.
Multiplying by $\sigma_1$ and using the second identity in \eqref{eq:wf-boundary-sign} gives
\[
 \sigma_1\sigma_0
 =2w_x+2q(1-\alpha_0)(w_x+w_f)+q\sigma_1\sqrt{2w_\Sigma}>0.
\]
Thus $b_{-1}>0$.
\end{proof}

\begin{lemma}[Zero-chain conditions for the function-value data]\label{lem:wf-chain}
Let $\kappa$ be as in \cref{lem:wf-scalars}, fix $(\Delta x)_0>0$, and take
\begin{align}
 \gamma_i&=(\Delta x)_i/\ell_i\qquad(0\le i<N),\label{eq:wf-gamma}\\
 \delta_i&=(1-\alpha_i)(\Delta x)_i+\alpha_i\gamma_i\quad(0\le i<N),\qquad
 \gamma_N=r(\Delta x)_N.\label{eq:wf-geometry-data}
\end{align}
The geometric recurrence \eqref{eq:geometric-recurrence} determines $(\Delta x)_i>0$ for $0\le i\le N$, and these data satisfy the hypotheses of \cref{lem:coordinate-assumptions}.
Moreover, $\mathcal K_N$ contains $p=c\,\mathbf e_N$ with $c=2w_x(\Delta x)_N/(\kappa rb_{-1})\ge0$.
Write $\operatorname{aff}\mathcal K_N$ for the affine hull of $\mathcal K_N$.
If $w_x>0$, then $0\notin\operatorname{aff}\mathcal K_N$, so $0$ is an additional vertex of the simplex $\mathcal K$; if $w_x=0$, then $p=0\in\operatorname{ri}\mathcal K_N$.
\end{lemma}
\begin{proof}
Starting from $(\Delta x)_0>0$, suppose $(\Delta x)_i>0$ at some $i<N$.
Since $\ell_i>1$ and $\delta_i$ is a strict convex combination of $(\Delta x)_i$ and $\gamma_i$, we have $0<\gamma_i<\delta_i<(\Delta x)_i$.
By \eqref{eq:wf-geometry-data}, \eqref{eq:wf-gamma}, and \eqref{eq:wf-b-backward}, $(\gamma_i-q\delta_i)/\gamma_i=b_{i-1}/b_i>0$, so $q\delta_i<\gamma_i$.
The geometric recurrence and the positive ratio $\gamma_{i+1}/(\Delta x)_{i+1}$ then determine $(\Delta x)_{i+1}>0$.

To find a point of $\mathcal K_N$ on the last coordinate axis, set
\begin{equation*}
 \pi_k=\frac{q(1-\alpha_{k-1})+2w_x b_{k-1}/(\kappa b_{-1})}{r^2}\qquad(0\le k\le N).
\end{equation*}
The boundary condition $\kappa\alpha_{-1}=A_0$ and the definition of $r^2$ give $\pi_0=1$, so $p=\pi_N\bar h_N+\sum_{i<N}(\pi_i-\pi_{i+1})\bar h_i$ is an affine combination.
By \eqref{eq:coordinate-oracle-vectors}, its first $N$ coordinates vanish if and only if
\begin{equation*}
 \frac{b_{i-1}}{b_i}\,\pi_{i+1}=\pi_i-q\ell_i\qquad(0\le i<N).
\end{equation*}
The formula for $\pi_k$ satisfies this recurrence since \eqref{eq:wf-ratio} and \eqref{eq:wf-backward} imply
\begin{equation}\label{eq:wf-terminal-projection}
 (1-\alpha_{i-1})-(1-\alpha_i)\frac{b_{i-1}}{b_i}=r^2\ell_i\qquad(0\le i<N).
\end{equation}
The formula gives $\pi_k>0$, and multiplying the recurrence by $\gamma_i$ gives $\pi_{i+1}-\pi_i=q\bigl(\pi_i\delta_i-(\Delta x)_i\bigr)/(\gamma_i-q\delta_i)\le0$ whenever $\pi_i\le1$.
Thus $1=\pi_0\ge\pi_1\ge\cdots\ge\pi_N>0$, so $p\in\mathcal K_N$.
Its last coordinate is $\pi_N\gamma_N-q(\Delta x)_N=2w_x(\Delta x)_N/(\kappa r b_{-1})$.
The recurrence with $\pi_0=1$ determines the affine coefficients uniquely, so $p$ is the only point of $\operatorname{aff}\mathcal K_N$ on the last coordinate axis.
When $w_x>0$, its last coordinate is positive, so adding $0$ gives one additional simplex vertex.
When $w_x=0$, we have $q>0$, and $\pi_i\delta_i<(\Delta x)_i$ gives $\pi_{i+1}<\pi_i$ at every step.
Then $p=0$ with all its coefficients positive, so $0\in\operatorname{ri}\mathcal K_N$.
Thus \cref{lem:coordinate-assumptions} applies.
\end{proof}

\begin{proposition}[Restricted minimum on the function-value chain]\label{prop:wf-minimum}
Use the data of \cref{lem:wf-chain}, and fix the common scale by $D_w=1$.
Then the point
\begin{equation}\label{eq:wf-sharp-output}
 \bar x_N=\Delta x-\sum_{i<N}\delta_i\mathbf e_i
\end{equation}
minimizes $W$ over $\Delta x+V_N$, and
\begin{equation}\label{eq:lower-value-wf}
 \min_{x\in\Delta x+V_N} W(x)=\tau=\frac{1}{(1-q)\kappa}.
\end{equation}
Every minimizer $x$ satisfies $h(x)=\bar h_N$, the minimizer is unique if $q>0$, and $W(x)>\tau$ for every $x\in\Delta x+V_{N-1}$.
\end{proposition}
\begin{proof}
Let $W_N$ be the quadratic obtained by fixing $h=\bar h_N$ in \eqref{eq:envelope}.
Since $\bar h_N\in\mathcal K$, we have $W\ge W_N$, with equality exactly at the points $x$ with $h(x)=\bar h_N$.
Equation~\eqref{eq:coordinate-oracle-vectors} gives $\bar h_N=\gamma_N\mathbf e_N-q\bar x_N$, so $\nabla W_N(\bar x_N)=\gamma_N\mathbf e_N$ and $W_N$ is minimized over $\Delta x+V_N$ at $\bar x_N$.
Set $n=T(\bar x_N)-\bar h_N=\bar x_N-\gamma_N\mathbf e_N$.
The first equality below follows from \eqref{eq:wf-geometry-data} and the geometric recurrence, and the second, after dividing by $\gamma_j$, from \eqref{eq:wf-geometry-data}, \eqref{eq:wf-gamma}, \eqref{eq:wf-alpha-backward}, and the second identity in \eqref{eq:wf-ratio}:
\begin{equation*}
 \ip{n}{\bar d_{j-1}}=\gamma_j\bigl[\alpha_{j-1}(\Delta x)_j-((\Delta x)_j-\delta_j)\bigr]
 =-\alpha_j\gamma_j(\gamma_j-q\delta_j),
 \qquad (1\le j<N).
\end{equation*}
For $j=N$, the same computation with $\alpha_{N-1}=1-r$ and $\gamma_N=r(\Delta x)_N$ gives
\begin{equation*}
 \ip{n}{\bar d_{N-1}}=\gamma_N\bigl[\alpha_{N-1}(\Delta x)_N-\ip{\mathbf e_N}{n}\bigr]=0.
\end{equation*}
Since $\bar d_{j-1}=\bar h_{j-1}-\bar h_j$, the values $\ip{n}{\bar h_j}$ are nondecreasing in $j$, so $\bar h_N$ maximizes $\ip{n}{h}$ over $\mathcal K_N$.
To check the projection condition at $0$, use the point $p\in\mathcal K_N$ from \cref{lem:wf-chain}.
Since $p$ is a nonnegative multiple of $\mathbf e_N$ and $\ip{\mathbf e_N}{n}=(1-r)(\Delta x)_N>0$, we have $\ip{n}{p}\ge0$ and hence $\ip{n}{-\bar h_N}=\ip{n}{p-\bar h_N}-\ip{n}{p}\le0$.
Hence the projection condition \eqref{eq:projection-condition} holds on $\mathcal K$, so $h(\bar x_N)=\bar h_N$ and $W(\bar x_N)=W_N(\bar x_N)$.
Therefore $\bar x_N$ minimizes $W$ over $\Delta x+V_N$, and every minimizer $x$ satisfies $W(x)=W_N(x)$, hence $h(x)=\bar h_N$.
The minimizer is unique for $q>0$ because $W_N$ is then strictly convex.
At points in $\Delta x+V_{N-1}$, \cref{prop:zero-chain} gives $h(x)\in\mathcal K_{N-1}$, which excludes $\bar h_N$ by affine independence, so $W>W_N\ge W_N(\bar x_N)$ there.

To compute the minimum, write $t_i=(\Delta x)_i\gamma_i$.
Evaluating $W_N$ gives $2(1-q)W_N(\bar x_N)=2t_N-\gamma_N^2-q\norm{\bar x_N}^2$.
Equations~\eqref{eq:wf-geometry-data} and~\eqref{eq:geometric-recurrence} give
\begin{equation*}
 (\Delta x)_i-\delta_i=\alpha_i\bigl((\Delta x)_i-\gamma_i\bigr),\qquad
 t_{i+1}=(\gamma_i-q\delta_i)\bigl((\Delta x)_i-\gamma_i\bigr)
 \qquad(0\le i<N).
\end{equation*}
Substituting these expressions and matching coefficients using \eqref{eq:wf-ratio} and \eqref{eq:wf-alpha-backward} gives
\begin{equation}\label{eq:wf-budget}
 \begin{aligned}
  &2\effw(\Delta x)_i^2+q\kappa\bigl((\Delta x)_i-\delta_i\bigr)^2+(2w_g-A_0)\mathbf1_{\{i=0\}}\gamma_i^2\\
  &\qquad=2\kappa(\alpha_i t_{i+1}-\alpha_{i-1}t_i)+\kappa P_i\bigl((\Delta x)_i-\ell_i\gamma_i\bigr)^2 .
 \end{aligned}
\end{equation}
The squares vanish because $(\Delta x)_i=\ell_i\gamma_i$ by \eqref{eq:wf-gamma}.
When we sum \eqref{eq:wf-budget}, the intermediate terms $\alpha_i t_{i+1}$ cancel.
Using \eqref{eq:coordinate-budget} and the boundary condition $\kappa\alpha_{-1}=A_0$ then gives
\begin{align*}
 2D_w+q\kappa\norm{\bar x_N}^2
 &=2\kappa\alpha_{N-1}t_N+(2\effw+q\kappa)(\Delta x)_N^2\\
 &=\kappa(2t_N-\gamma_N^2),
\end{align*}
where the last equality uses $2\effw+q\kappa=\kappa r^2$, $\alpha_{N-1}=1-r$, and $\gamma_N=r(\Delta x)_N$.
Thus
\begin{equation}\label{eq:wf-target}
 D_w=(1-q)\kappa W_N(\bar x_N).
\end{equation}
Since $D_w=1$ and $W(\bar x_N)=W_N(\bar x_N)$, \eqref{eq:wf-target} gives \eqref{eq:lower-value-wf}.
\end{proof}

With $t_i=(\Delta x)_i\gamma_i$ and \eqref{eq:wf-algorithm-scalars}, summing \eqref{eq:wf-budget} shows that the terms of $D_w$ in \eqref{eq:coordinate-budget} through coordinate $i-1$ sum to $A_it_i-(q\kappa/2)\sum_{j<i}((\Delta x)_j-\delta_j)^2$ for $1\le i\le N$, whereas for the minimizing ratios in \cref{sec:lower-distance} they sum to $B_{i-1}=A_is_i\delta_i^2=A_i(\Delta x)_i\gamma_i$.
The extra sum is the contribution of $q\kappa\norm{\bar x_N}^2$ that forces the backward computation.

\section{Certificate existence, coefficient balances, and output coordinates}\label{sec:recovery}
\begin{lemma}[Cumulative and oracle-vector arrays]\label{lem:parametrizations}
For a fixed-step method $C$ at $L=1$, its oracle-vector array $J$ satisfies
\begin{equation}\label{eq:J}
 x_i-x_\star=\Delta x-\sum_{j<i}J_{i,j}u_j,\qquad
 J=C(I+qC)^{-1},\qquad C=J(I-qJ)^{-1}.
\end{equation}
The two formulas give a bijection on strictly lower triangular arrays.
\end{lemma}
\begin{proof}
Substituting $x_i-x_0=-\sum_{j<i}C_{i,j}g_j$ into $u_i$ gives $u=(I+qC)g$ with the vectors stacked in query order.
Hence the displacement is $-C(I+qC)^{-1}u$.
Nilpotence gives the inverse of $I+qC$ as a finite geometric series and makes $J$ strictly lower triangular.
Then $I-qJ=(I+qC)^{-1}$, which gives the inverse formula, and the same reasoning applies starting from $J$.
\end{proof}

\begin{lemma}[Triangular output coordinates]\label{lem:output-coordinates}
Let $W$ be a zero-chain in the normalized coordinates of \cref{sec:instances}, and let $\bar x_N=\Delta x-\sum_{j<N}\delta_j\mathbf e_j$.
The coordinates $\beta_i$ of $x_0-\bar x_N$ in $\bar u_0,\ldots,\bar u_{N-1}$ obey
\begin{equation}\label{eq:output-row}
 \frac{\gamma_i}{\delta_i}\beta_i=1-q\sum_{i<j<N}\beta_j
 \qquad(0\le i<N).
\end{equation}
Suppose that a fixed-step method $C$ with oracle-vector array $J$ has oracle vectors $u_0,\ldots,u_{N-1}$ on $W$ that form the triangular basis of $V_N$ obtained by chain advancement.
If, for some $0\le i<N$, $x_N=\bar x_N$ and $u_j=\bar u_j$ for $i\le j<N$, then $J_{N,j}=\beta_j$ for $i\le j<N$.
\end{lemma}
\begin{proof}
Coordinate $i$ of $x_0-\bar x_N=\sum_{j<N}\beta_j\bar u_j$ is $\delta_i=\gamma_i\beta_i+q\delta_i\sum_{j>i}\beta_j$.
Dividing by $\delta_i$ gives \eqref{eq:output-row}.
For the actual basis, \cref{lem:parametrizations} gives $x_0-x_N=\sum_{j<N}J_{N,j}u_j$.
Chain advancement gives $u_j$ a nonzero coordinate at $j$ and zero coordinates after $j$.
Thus, when $x_N=\bar x_N$ and the two bases agree from $i$ onward, comparing the two expansions from coordinate $N-1$ down to $i$ gives $J_{N,j}=\beta_j$ for $i\le j<N$.
\end{proof}

\subsection{Certificate existence}\label{app:certificate}
\begin{proof}[Proof of \cref{lem:common-cert}]
With $\Gamma$ and $\nu$ from~\eqref{eq:certgap-linear}, the auxiliary performance estimation problem is
\begin{equation*}
 \begin{array}{ll}
  \textnormal{maximize} & -\tr(\Gamma G)-\nu^TF\\
  \textnormal{subject to}
    & G\succeq0,\quad G_{1,1}\le1,\\
    & \islack_{i,j}(Y)\ge0\quad(i,j\in\idxset,\ i\ne j).
 \end{array}
\end{equation*}
Here $G_{1,1}=\norm{\Delta x}^2$.
The last interpolated index is $N-1$ for the distance criteria, whose slack involves neither $g_N$ nor $f_N$, and $N$ for the function-value criteria, so $G$ has order $N+1$ and $N+2$, respectively.
The ambient dimension bounds allow every feasible Gram matrix to be realized, and exact interpolation \citep[Corollary~1]{taylorSmoothStronglyConvex2017} then realizes every feasible pair as a trajectory of $C$.
For $\Delta x\ne0$, the assumptions of \cref{lem:common-cert} give $D_w>0$, so the optimality condition $\E(C)=\tau$ implies $\certgap(Y)\ge0$.
For $\Delta x=0$ the trajectory is constant and $\certgap(Y)=0$.
The primal optimum is therefore zero, with $Y=0$ feasible.

For each noninitial interpolated index $i$, \cref{cor:advance} gives $C_{i,i-1}\ne0$.
In the fixed-step form $x_i=x_0-\sum_{k<i}h_{i,k}g_k$ of \citet[Definition~4]{taylorSmoothStronglyConvex2017}, this is the nondegeneracy condition $h_{i,i-1}=C_{i,i-1}/L\ne0$ under which their Theorem~6 proves strong duality and dual attainment for $0\le\mu<L$.
The changes to oracle vectors and shifted values are invertible, and a strictly feasible point of their problem restricts to the subproblem without $g_N$ and $f_N$, so the same Slater argument applies in these coordinates.
Let $\lambda_{i,j}\ge0$ and $S\succeq0$ be the multipliers of the constraints $\islack_{i,j}(Y)\ge0$ and $G\succeq0$.
The dual objective is the nonnegative multiplier of $G_{1,1}\le1$.
At a dual optimum this multiplier vanishes, and stationarity in $Y$ gives \eqref{eq:common-cert}.
\end{proof}

\subsection{Coefficient balances}\label{app:coefficient-balances}
\begin{proof}[Proof of \cref{lem:coefficient-balances}]
Rearrange \eqref{eq:common-cert} as
\begin{equation*}
 \nu^TF-\sum_{s\ne t}\lambda_{s,t}\islack_{s,t}(Y)=\tr\bigl((S-\Gamma)G\bigr).
\end{equation*}
The coefficient of $\phi_i$ in $\islack_{s,t}$ is $+1$ for $s=i$ and $-1$ for $t=i$, so matching function-value coefficients gives~(a).
In the coefficient of $\norm{u_i}^2$, the inner product in $-\islack_{s,t}$ can contribute only on an edge $s\to i$ from a later oracle node.
Under the hypothesis of~(b), only the squared-gradient terms contribute, each incident edge contributing its multiplier divided by $2(1-q)$.
Matching $S_{i,i}-\Gamma_{i,i}$ and using~(a) gives~(b).

For $j<i$, the coefficient of $\ip{u_i}{u_j}$ comes from the two edges $i-1\to i$ and $\star\to i$.
Their receiving gradient contains $u_i$ and the displacement of the receiving query contains $u_j$.
On $i-1\to i$ there is also a squared-gradient difference that contributes $-\lambda_{i-1,i}/(1-q)$ when $j=i-1$.
Since $S-\Gamma$ and $G$ are symmetric, the mixed coefficient on the right-hand side is $2(S_{i,j}-\Gamma_{i,j})$.
Matching it to the contribution of the two edges gives
\begin{equation*}
 2(S_{i,j}-\Gamma_{i,j})=\lambda_{i-1,i}\left(J_{i,j}-J_{i-1,j}
        -\frac{\mathbf1_{\{j=i-1\}}}{1-q}\right)+\lambda_{\star,i}J_{i,j},
\end{equation*}
which rearranges to~(c).
\end{proof}

\section{Recovering \ITEMx}\label{sec:distance}
Use the distance instance in \cref{sec:lower-distance}, with its ratios $s_i$ and its value $\tau$.
\paragraph{Output coordinates and cut calculation.}
For the values $\beta_i=\sqrt{\tau\hat A_{i+1}}$ from \cref{def:certificate-parameters}, \eqref{eq:distance-scalars} and \eqref{eq:lower-value-distance} give $s_{N-1}\beta_{N-1}=1$.
For $1\le i<N$, \eqref{eq:distance-scalars} and \eqref{eq:I3} give $s_i\beta_i-q\beta_i=s_{i-1}\beta_{i-1}$.
Summing these differences gives
\begin{equation}\label{eq:itemx-output-coordinates}
 s_i\beta_i=1-q\sum_{i<j<N}\beta_j\qquad(0\le i<N).
\end{equation}
This is the triangular system \eqref{eq:output-row} with $\gamma_i/\delta_i=s_i$, so the $\beta_i$ are the output coordinates.
In shifted coordinates the function-value coefficients are $\nu_i=2\tau w_f\mathbf1_{\{i=0\}}$, and the Gram part is
\begin{equation}\label{eq:certgap-common-x}
 \tr(\Gamma G)=\tau(w_x+qw_f)\norm{\Delta x}^2+\tau w_g\norm{u_0}^2-\norm{x_N-x_\star}^2 .
\end{equation}
This follows from $g_0=u_0$ and $f_0-f_\star=\phi_0+q\norm{\Delta x}^2/2$.

\begin{proof}[Proof of \cref{lem:distance-cut}]
The cut partitions $\idxset$ into $\idxset_{\le i}$ and its complement, which contains $\star$.
The certificate identity \eqref{eq:common-cert} holds for arbitrary $(G,F)$, so we choose data for which only edges directed from $\idxset_{\le i}$ to its complement can contribute.
Set $\norm{\Delta x}=1$, $u_j=0$ for $j\in\idxset_{\le i}$, and $u_j=q\Delta x$ for $i<j<N$, and choose the values $\phi_j$ so that $\islack_{\star,j}=0$ for all queries $j$.
For $j\le i$, $x_j-x_\star=\Delta x$ and $h_j=-q\Delta x$, so the choice $\islack_{\star,j}=0$ gives $\phi_j=-q-q^2/(2(1-q))$.
For $i<j<N$, $h_j=0$ and $\phi_j=0$.
Hence $D_w=\effw$, and since $J_{N,j}=\beta_j$ for $i<j<N$, \eqref{eq:itemx-output-coordinates} gives the output displacement $s_i\beta_i\Delta x$.
Edges within either side have zero slack by \eqref{eq:residual}, and each edge from $\idxset_{\le i}$ to its complement has slack $\phi_i-q^2/(2(1-q))=-q/(1-q)$.
Since $S=0$ and the multipliers from later queries into $\idxset_{\le i}$ vanish by assumption, the certificate identity and \eqref{eq:distance-scalars} give
\begin{equation*}
 \sum_{k\in\idxset_{\le i}}\sum_{\ell\in\idxset\setminus\idxset_{\le i}}\lambda_{k,\ell}
 =\frac{1-q}{q}\bigl((s_i\beta_i)^2-\tau\effw\bigr)
 =(1-q)\tau A_{i+1}=\alpha_i.
\end{equation*}
\end{proof}

\paragraph{Recovering and certifying the method.}
To construct a method, prescribe $(\lambda,S)$ by the values in \eqref{eq:oracle-certificate-x} and set $J_{N,j}=\beta_j$ for $0\le j<N$.
Apply the recurrence in \cref{lem:coefficient-balances}(c) with $2(S_{i,j}-\Gamma_{i,j})=2\beta_i\beta_j$ for $j<i<N$ to compute the query rows.
For $X_i=x_0-x_i$, the row recursion is
\begin{equation*}
 A_{i+1}X_i=A_i\left(X_{i-1}+\frac{u_{i-1}}{1-q}\right)
      +\frac{2\beta_i}{(1-q)\tau}\sum_{j<i}\beta_j u_j\qquad(1\le i<N).
\end{equation*}
For $i\ge1$, set $\hat a_i=\sqrt{\tau(qA_i+\effw)}$ and $Z_i=\bigl(\sum_{j<i}\beta_j u_j\bigr)/\hat a_i$.
Set $Z_0=0$ and $z_i=x_0-Z_i$.
The scalar relations give $\hat a_{i+1}=s_i\beta_i$ and, for $i\ge1$, $\hat a_{i+1}=\hat a_i+q\beta_i$ and
$2\beta_i\hat a_i/\tau=(1-q)A_{i+1}-A_i$.
The first two identities give $Z_{i+1}=Z_i+(u_i-qZ_i)/s_i$, including $i=0$ by $Z_0=0$.
The last one converts the row recursion to the query update because $x_0-x_{i-1}^+=(1-q)X_{i-1}+u_{i-1}$ at $L=1$.
Returning to $x_i$ and $z_i$ gives
\begin{align}\label{eq:itemx-updates}
 x_i&=z_i+\frac{A_i}{(1-q)A_{i+1}}(x_{i-1}^+-z_i) &&(1\le i<N),\notag\\
 z_{i+1}&=z_i-\frac{g_i-q(x_i-z_i)}{s_i} &&(0\le i<N).
\end{align}
Here $x_i^+=x_i-g_i$, and the recovered output is $z_N$ because $\hat a_N=1$ by \eqref{eq:lower-value-distance}.
These are the \ITEMx updates.

\Cref{itemx:lem:lyapunov} below verifies these updates directly.
Multiplying its identities by $\tau$ and summing gives \eqref{eq:common-cert} with the multipliers and $S=0$ in \eqref{eq:oracle-certificate-x} on arbitrary data, so the recovered array attains \eqref{eq:lower-value-distance}.

\subsection{Lyapunov decrease and rate}\label{itemx:sec:upper}
At $L=1$ define
\begin{equation}\label{itemx:eq:lyapunov}
 \Psi_0=D_w,\qquad
 \Psi_k=(qA_k+\effw)\norm{z_k-x_\star}^2
         +(1-q)A_k\islack_{k-1,\star}\qquad(1\le k\le N).
\end{equation}
At general $L$, the interpolation slack in this formula is evaluated on the normalized objective $f/L$.

\begin{lemma}[Decrease of the \ITEMx Lyapunov function]\label{itemx:lem:lyapunov}
For every instance, the normalized iterates satisfy
\begin{align}
 \Psi_0-\Psi_1&=(1-q)(A_1-A_0)\islack_{\star,0},\label{itemx:eq:decrease-initial}\\
 \Psi_k-\Psi_{k+1}
   &=(1-q)\bigl(A_k\islack_{k-1,k}+(A_{k+1}-A_k)\islack_{\star,k}\bigr)
     \qquad(1\le k<N),\label{itemx:eq:decrease-step}\\
 \Psi_N-\norm{z_N-x_\star}^2/\tau
   &=(1-q)A_N\islack_{N-1,\star}.\label{itemx:eq:decrease-final}
\end{align}
\end{lemma}
\begin{proof}
Since \cref{alg:itemx} commutes with translations of $f$ and $x_0$, we may take $x_\star=0$.
Then $h_k=g_k-qx_k$ and $f_k-f_\star=\phi_k+\tfrac q2\norm{x_k}^2$ by \eqref{eq:oracle-vector} and \eqref{eq:shifted-notation}, and $x_{k-1}^+=x_{k-1}-g_{k-1}=(1-q)x_{k-1}-h_{k-1}$.
At $L=1$, the update for $z_{k+1}$ in \cref{alg:itemx} reads
\begin{equation*}
 s_kz_{k+1}=(s_k-q)z_k-h_k\qquad(0\le k<N).
\end{equation*}
The last identity \eqref{itemx:eq:decrease-final} follows from \eqref{itemx:eq:lyapunov} and $\tau=(qA_N+\effw)^{-1}$.

Fix $0\le k<N$, write $\hat A=\hat A_{k+1}$ as in \eqref{eq:distance-scalars}, and let $E_k$ be the left-hand side minus the right-hand side of \eqref{itemx:eq:decrease-initial} for $k=0$ and of \eqref{itemx:eq:decrease-step} for $k\ge1$.
Expanding the slacks by \eqref{eq:residual} cancels the function-value terms, using $2w_f=(1-q)A_0$ for $k=0$.
For $k\ge1$, the terms in $\norm{h_{k-1}}^2$ also cancel, and the terms containing $x_{k-1}$, $h_{k-1}$, or $x_k$ sum to $\ip{h_k}{A_kx_{k-1}^+-(1-q)A_{k+1}x_k}$.
The query update of \cref{alg:itemx} turns this into $-\bigl((1-q)A_{k+1}-A_k\bigr)\ip{h_k}{z_k}$.
For $k=0$, substitute $x_0=z_0$ and $g_0=h_0+qz_0$ into $D_w$.
In both cases, the coefficient of $\norm{h_k}^2$ is $\hat A$, and \eqref{eq:distance-scalars} simplifies the coefficients of $\norm{z_k}^2$ and $\ip{h_k}{z_k}$ to
\begin{align*}
 qA_k+\effw+q^2(\hat A-A_{k+1})&=\hat A(s_k-q)^2,\\
 A_k-(1+q)A_{k+1}+2q\hat A&=-2\hat A(s_k-q).
\end{align*}
Thus
\begin{equation*}
 E_k=\hat A\norm{(s_k-q)z_k-h_k}^2-(qA_{k+1}+\effw)\norm{z_{k+1}}^2,
\end{equation*}
which vanishes by the update for $z_{k+1}$ and $\hat A s_k^2=qA_{k+1}+\effw$.

The computation uses only the updates, so the three identities hold for arbitrary vectors $x_0,g_0,\ldots,g_{N-1}$ and values $f_0,\ldots,f_{N-1}$.
On every instance, the right-hand sides are nonnegative by interpolation and \cref{item:lem:seq}.
\end{proof}

\begin{corollary}[Accelerated rate]\label{item:cor:rate}
For fixed $w$ and $0<q<1$, the value $\tau$ lies between
\begin{equation}\label{eq:itemx-rate}
 \frac{(1-\sqrt q)^{2(N-1)}}{qA_1}
 \qquad\text{and}\qquad
 \frac{(1-\sqrt q)^{2(N-1)}}{qA_1+\effw}.
\end{equation}
The first expression is the upper bound if $\effw\ge0$ and the lower bound if $\effw\le0$.
In particular, $\tau=\Theta((1-\sqrt q)^{2N})$, with equality of the two bounds when $\effw=0$.
\end{corollary}
\begin{proof}
If $\effw\ge0$, the second identity in \eqref{eq:I3} gives $\sqrt{A_{k+1}}\ge\sqrt{A_k}/(1-\sqrt q)$.
Thus $\tau\le1/(qA_N)$ gives the first bound.
For $a_k=\sqrt{qA_k+\effw}$, the first identity gives $a_{k+1}-a_k=\sqrt{q(a_{k+1}^2-\effw)}\le\sqrt q\,a_{k+1}$.
Iterating gives $a_N\le a_1/(1-\sqrt q)^{N-1}$, and $\tau=a_N^{-2}$ gives the second bound.
When $\effw\le0$, both recurrence inequalities and the comparison of $\tau$ with $1/(qA_N)$ reverse.
\end{proof}

Substituting $A_1$ from \eqref{eq:itemx-initialization} into \eqref{eq:itemx-rate} shows that the prefactor of $(1-\sqrt q)^{2N}$ is of order $1/q$ for $w=(0,1,0)$ and $1/q^2$ for $w=(0,0,1)$ as $q\downarrow0$.
These orders reflect that $\norm{x_0-x_\star}^2$ can be as large as $2(f_0-f_\star)/\mu$ and $\norm{g_0}^2/\mu^2$, respectively.
For $w=(1,0,0)$, the prefactor lies between $(1+\sqrt q)^2/(1+q)^2$ and $(1+\sqrt q)^2/(4q)$.

\begin{proposition}[Triple momentum when $\effw=0$]\label{prop:itemx-tmm}
Let $L>0$, $0<q=\mu/L<1$, and suppose $\effw=0$.
For the \ITEMx iterates, write $x_k^+=x_k-g_k/L$ and define
\begin{equation*}
 m_k=\frac{2\sqrt q}{1+\sqrt q}\,L(x_{k-1}^+-z_k)\qquad(1\le k\le N).
\end{equation*}
Then $m_1=\frac{2\sqrt q}{1+\sqrt q}(1/s_0-1)g_0$, and the query and momentum updates are
\begin{align*}
 x_k&=x_{k-1}-\frac{g_{k-1}+m_k}{L},\\
 m_{k+1}&=\frac{(1-\sqrt q)^2}{1+\sqrt q}m_k
          +\frac{2(1-\sqrt q)}{1+\sqrt q}g_k
          \qquad(1\le k<N).
\end{align*}
The output is $z_N=x_{N-1}-\bigl(g_{N-1}+\frac{1+\sqrt q}{2\sqrt q}m_N\bigr)/L$.
\end{proposition}
\begin{proof}
The endpoint formulas in \cref{sec:lower-distance} give $s_k=\sqrt q$ and
$A_k/((1-q)A_{k+1})=(1-\sqrt q)/(1+\sqrt q)$ for $1\le k<N$.
Restoring $L$ in \eqref{eq:itemx-updates} replaces $g_k$ by $g_k/L$.
The query update then gives $x_k=x_{k-1}^+-m_k/L$ and $x_k-z_k=(1-\sqrt q)m_k/(2\sqrt q L)$.
The update for $z_{k+1}$ gives
\begin{equation*}
 x_k^+-z_{k+1}=(1-\sqrt q)(x_k-z_k)
                    +\frac{1-\sqrt q}{\sqrt q}\frac{g_k}{L}.
\end{equation*}
Multiplying by $2\sqrt q L/(1+\sqrt q)$ proves the momentum update.
The formulas for $m_1$ and $z_N$ follow from $z_1=x_0-g_0/(Ls_0)$ and the definition of $m_k$.
\end{proof}

With $\rho=1-\sqrt q$, these are the query, momentum, and output recurrences of \TMMGD, with an initial momentum determined by $s_0$ \citep[Algorithm~2]{vernimmenLimitedMemoryFirstOrderMethods2026}.
For $w=(0,0,1)$ the endpoint values in \cref{sec:lower-distance} give $s_0=2q/(1+q)$, so the initialization also agrees with \TMMGD.

\section{Recovering \ITEMwf}\label{sec:function}
Use the function-value instance in \cref{sec:lower-wf}.
The coordinates $\omega_i$ of $\Delta x$ in the basis $\bar u_0,\ldots,\bar u_N$ obey
\begin{equation}\label{eq:wf-geometry}
 \Delta x=\sum_{i=0}^N\omega_i\bar u_i,\qquad
 \alpha_i=1-r^2\sum_{j>i}\omega_j\quad(-1\le i\le N).
\end{equation}
To see that the second equality recovers the scalars of the function-value zero-chain, start at $\omega_N=1/r$.
If $r^2\sum_{j>i}\omega_j=1-\alpha_i$, coordinate $i$ gives
\begin{equation}\label{eq:wf-coordinate}
 r^2\omega_i=P_i\ell_i-q(1-\alpha_i)\alpha_i,\qquad
 \beta_i=b_i\bigl(\alpha_i+(1-\alpha_i)\ell_i\bigr).
\end{equation}
The first identity is \eqref{eq:wf-backward} and proves the backward step.
To verify the second identity, insert its right-hand side in the recursion for $b_{i-1}$ in \eqref{eq:wf-backward}.
Summing backward from $b_{N-1}=1$ gives $b_i=1-q\sum_{i<j<N}\beta_j$ for $0\le i<N$.
Since $\delta_i/\gamma_i=\alpha_i+(1-\alpha_i)\ell_i$, the proposed $\beta_i$ solve that triangular system.
Using \eqref{eq:wf-invariant}, expanding the two squares in \eqref{eq:wf-coordinate} cancels their cross terms.
Equation~\eqref{eq:wf-ratio} then gives the diagonal identity
\begin{equation}\label{eq:wf-diagonal}
 (1-q)q\beta_i^2+r^2\omega_i^2
 =2\alpha_i+\frac{2w_g-A_0}{\kappa}\mathbf1_{\{i=0\}}.
\end{equation}
In shifted coordinates the function-value coefficients are $\nu_i=2\tau w_f\mathbf1_{\{i=0\}}-\mathbf1_{\{i=N\}}$, and the Gram part is
\begin{equation}\label{eq:certgap-common-wf}
 \tr(\Gamma G)=\tau(w_x+qw_f)\norm{\Delta x}^2+\tau w_g\norm{u_0}^2
                 -\frac q2\norm{x_N-x_\star}^2 .
\end{equation}
This follows from $g_0=u_0$ and $f_i-f_\star=\phi_i+q\norm{x_i-x_\star}^2/2$.
For $0\le i<N$, if $\omega'_i=\omega_i$ and $qJ_{N,i}^2=q\beta_i^2$, then the remainder in \cref{lem:wf-star} and \eqref{eq:certgap-common-wf} give $2(1-q)(S_{i,i}-\Gamma_{i,i})=r^2\omega_i^2+(1-q)q\beta_i^2-2(1-q)\tau w_g\mathbf1_{\{i=0\}}$, and \eqref{eq:wf-diagonal} with $\tau=1/((1-q)\kappa)$ and $(1-q)\tau A_0=\nu_0$ turns this into
\begin{equation}\label{eq:wf-diagonal-balance}
 2(1-q)(S_{i,i}-\Gamma_{i,i})=2\alpha_i-\nu_i\qquad(0\le i<N).
\end{equation}

\paragraph{Multipliers at $\star$.}
\begin{proof}[Proof of \cref{lem:wf-star}]
Since the oracle vectors form a basis, the kernel of $\GW$ is spanned by $(1,-\omega'_0,\ldots,-\omega'_N)^T$.
By \cref{lem:comp-slack}, the remainder is $\psi\norm{\Delta x-\sum_i\omega'_iu_i}^2$ for some $\psi\ge0$.

To determine the edges into $\star$, write $n_i=((1-q)(x_i-x_\star)-h_i)/(1-q)$ for the projection residual.
Since $x_i-x_0\in V_N$ and $h_i=u_i-q\Delta x$, its last coordinate satisfies
\begin{equation*}
 (1-q)\ip{\mathbf e_N}{n_i}=(\Delta x)_N-\ip{\mathbf e_N}{u_i}
 \qquad(0\le i\le N).
\end{equation*}
For $i<N$, $u_i\in V_{i+1}\subseteq V_N$, so the right-hand side is $(\Delta x)_N>0$.
For $i=N$, \cref{cor:terminal} gives $u_N=\bar u_N$, so it equals $(\Delta x)_N-\gamma_N=(1-r)(\Delta x)_N>0$ by \eqref{eq:wf-geometry-data} and $0<r<1$.

When $w_x>0$, $\mathcal K_N$ contains a positive multiple of $\mathbf e_N$ (\cref{lem:wf-chain}).
The projection condition \eqref{eq:projection-condition} and the positive last coordinate of $n_i$ give $\islack_{i,\star}=\ip{n_i}{h_i}>0$.
Complementary slackness therefore gives $\lambda_{i,\star}=0$.

The following coefficient balances hold for both $w_x>0$ and $w_x=0$.
By \cref{lem:coefficient-balances}(a), the difference between the two sides of \eqref{eq:common-cert} is independent of $F$, so we can compare the coefficients involving $\Delta x$ with the original values $f_i-f_\star$ held fixed.
In those coordinates the slacks between oracle nodes have no terms involving $\Delta x$.
Both $\islack_{\star,i}$ and $\islack_{i,\star}$ have coefficient $-q/(2(1-q))$ on $\norm{\Delta x}^2$.
On $\ip{\Delta x}{u_j}$, $\islack_{\star,j}$ has coefficient $1/(1-q)$.
The slack $\islack_{i,\star}$ has coefficient $q/(1-q)$ if $i=j$ and $qJ_{i,j}$ if $i>j$.
The coefficients of $\norm{\Delta x}^2$ and $\ip{\Delta x}{u_j}$, respectively, give
\begin{align*}
 2(1-q)\psi&=2(1-q)\tau w_x+q\sum_i(\lambda_{\star,i}+\lambda_{i,\star}),\\
 2(1-q)\psi\omega'_j
 &=\lambda_{\star,j}+q\lambda_{j,\star}+q(1-q)\sum_{i>j}\lambda_{i,\star}J_{i,j}.
\end{align*}
For $w_x=0$, multiply the second identity by $u_j$, sum over $j$, and use the first identity to obtain
$\sum_j\lambda_{\star,j}h_j=q(1-q)n$, where $n=\sum_i\lambda_{i,\star}n_i$.
Complementary slackness gives $\lambda_{i,\star}\ip{n_i}{h_i}=0$.
Taking the inner product with $n$ and using \eqref{eq:indicator-residual} gives
\begin{equation*}
 q(1-q)\norm{n}^2=-\sum_{i\ne j}\lambda_{i,\star}\lambda_{\star,j}\islack_{i,j}\le0.
\end{equation*}
Since $w_x=0$ requires $q>0$, the inequality gives $n=0$.
Every $n_i$ has positive last coordinate, so every $\lambda_{i,\star}$ is zero.

With $\lambda_{i,\star}=0$, summing the identity in \cref{lem:coefficient-balances}(a) over the nonstar indices gives $\sum_i\lambda_{\star,i}=1-2\tau w_f$.
The two balances then give
\begin{equation*}
 2(1-q)\psi=r^2,\qquad \lambda_{\star,i}=r^2\omega'_i ,
\end{equation*}
which completes \eqref{eq:wf-kernel}.
\end{proof}

\paragraph{Recovering and certifying the method.}
We now construct a method attaining the normalized lower bound $\tau=1/((1-q)\kappa)$.
Use the multipliers and remainder of \eqref{eq:oracle-certificate-wf}, with remainder scale $\psi=r^2/(2(1-q))$, and set $J_{N,j}=\beta_j$ for $0\le j<N$.
Set $b_N=1$ and $\beta_N=0$ for the output row.
Using the prescribed output row in \eqref{eq:certgap-common-wf} gives $2(S_{i,j}-\Gamma_{i,j})=q\beta_i\beta_j+r^2\omega_i\omega_j/(1-q)$ for $j<i\le N$.
Since $\lambda_{i-1,i}+\lambda_{\star,i}=\alpha_i>0$ for $1\le i\le N$, the row recurrence in \cref{lem:coefficient-balances}(c) yields
\begin{equation}\label{eq:wf-rows}
 \alpha_i J_{i,j}=b_i\beta_j-\frac{1-\alpha_i}{1-q}\omega_j\qquad(0\le j<i\le N).
\end{equation}
The differences $b_i-b_{i-1}=q\beta_i$ and $\alpha_i-\alpha_{i-1}=r^2\omega_i$ follow from \eqref{eq:wf-b-backward}, \eqref{eq:wf-geometry}, and \eqref{eq:wf-coordinate}, including $i=N$ by the terminal values.
They give $2(S_{i,j}-\Gamma_{i,j})$ as the difference of consecutive right-hand sides whenever both rows contain column $j$.
The new column starts with $b_j\beta_j-(1-\alpha_j)\omega_j/(1-q)=\alpha_j/(1-q)$ by \eqref{eq:wf-invariant} and \eqref{eq:wf-coordinate}.
At $i=N$, \eqref{eq:wf-rows} agrees with the prescribed output row since $b_N=\alpha_N=1$.

At $L=1$, \cref{alg:itemwf} uses $\alpha_i=A_{i+1}/\kappa$ and $\ell_i=\zeta_{i+1}/\sigma_{i+1}$.
To verify that it realizes \eqref{eq:wf-rows}, let $Z_i=x_0-z_i$ and $H_i=x_0-v_{i-1}$ and write their intended values as
\begin{equation*}
 Z_i=\frac{1}{b_{i-1}}\sum_{j<i}\beta_j u_j,\qquad
 H_i=\sum_{j<i}\omega_j u_j+\frac{q(1-\alpha_{i-1})}{r^2}Z_i
 \qquad(0\le i\le N).
\end{equation*}
The empty sums give $Z_0=H_0=0$, as required by the initialization.
For $1\le i<N$, summing \eqref{eq:wf-rows} against $u_j$ gives the query displacement in \eqref{eq:J}.
Using the state formulas and the identity
\begin{equation*}
 (1-q)r^2 b_i b_{i-1}+q(1-\alpha_i)(1-\alpha_{i-1})=(1-q\alpha_i)r^2
\end{equation*}
from \eqref{eq:wf-invariant}, \eqref{eq:wf-b-backward}, and \eqref{eq:wf-terminal-projection}, this displacement is $Z_i+\frac{1-\alpha_i}{(1-q)\alpha_i}(Z_i-H_i)$.
This agrees with the query update, including $i=0$.

For $0\le i<N$, the sum defining $Z_i$ gives $b_iZ_{i+1}=b_{i-1}Z_i+\beta_i u_i$.
Using this identity in $H_{i+1}-H_i$ gives coefficients $\ell_i$ on $u_i$ by \eqref{eq:wf-coordinate} and $-q\ell_i$ on $Z_i$ by \eqref{eq:wf-terminal-projection}.
This is the update for $v_i$ since $u_i-qZ_i=g_i-q(x_i-z_i)$.
The query displacement and the update for $v_i$ then give
\begin{align*}
 x_0-\bigl(v_i+\alpha_i(x_i^+-v_i)\bigr)
 &=\bigl(1-q[\alpha_i+(1-\alpha_i)\ell_i]\bigr)Z_i
   +\bigl(\alpha_i+(1-\alpha_i)\ell_i\bigr)u_i\\
 &=\frac{b_{i-1}Z_i+\beta_i u_i}{b_i}=Z_{i+1},
\end{align*}
by \eqref{eq:wf-b-backward} and \eqref{eq:wf-coordinate}.
Since $b_{N-1}=1$, the output $z_N$ realizes the last row of \eqref{eq:wf-rows}.
\Cref{lem:normalization} extends the equivalence to general $L$.

For the upper bound, the prescribed multipliers satisfy the identity in \cref{lem:coefficient-balances}(a), and the recovered rows satisfy the recurrence in \cref{lem:coefficient-balances}(c).
For $i<N$, \eqref{eq:wf-diagonal-balance} gives $2(1-q)(S_{i,i}-\Gamma_{i,i})=2\alpha_i-\nu_i=\lambda_{i\to}+\lambda_{\to i}$.
At $i=N$, this coefficient is $r^2\omega_N^2=1=\lambda_{\to N}$, with $\lambda_{N\to}=0$.
In original function-value coordinates, the remaining mixed coefficients of \eqref{eq:common-cert} vanish because $\lambda_{\star,i}/(1-q)=2\psi\omega_i$.
The $\norm{\Delta x}^2$ coefficient on the right is $\psi-q(1-2\tau w_f)/(2(1-q))=\tau w_x$.
The ordered sequence gives nonnegative multipliers and $S\succeq0$.
This verifies \eqref{eq:common-cert} on arbitrary data and proves that the recovered array attains \eqref{eq:lower-value-wf}.
In particular, if two values of $\kappa$ satisfied the conditions of \cref{lem:wf-scalars}, each would give both a lower bound and a matching upper bound at its value $1/((1-q)\kappa)$.
The two values must coincide, so $\kappa$ is unique.
\citet[Theorem~2.3]{droriExactOracleComplexity2026} states the same uniqueness for the corresponding risk coefficient $2w_\Sigma/((1-q)\kappa)$.

\section{Smooth convex criteria}\label{app:convex}
This appendix proves \cref{prop:convex-wf} and gives the minimax values for the distance criterion and the function-value criterion with $w_x=0$.

At $q=0$ and $w_x>0$, the scalar sequence for \ITEMwf is
\begin{align}
 A_0&=2w_f,\notag\\
 A_1-A_0&=2\sqrt{w_x(A_1-A_0/2+w_g)},\notag\\
 A_{i+1}-A_i&=2\sqrt{w_xA_{i+1}}\qquad(1\le i<N),\label{eq:itemwf-convex-sequence}\\
 A_{N+1}-A_N&=\sqrt{2w_x A_{N+1}}.\notag
\end{align}
At each step, take the unique solution with $A_{i+1}>A_i$.

At $L=1$, \eqref{eq:lower-value-wf} gives the lower bound $1/A_{N+1}$ over all gradient-span methods when $d\ge N+1$.
The certificate verified in \cref{sec:function} for the rows in \eqref{eq:wf-rows} gives the matching upper bound for \ITEMwf$(w)$.
Thus \ITEMwf$(w)$ attains the normalized minimax value $1/A_{N+1}$.

\begin{proof}[Proof of \cref{prop:convex-wf}]
By \cref{assumption:normalization}, the lower bound $1/A_{N+1}$ at $L=1$ gives the lower bound $L/A_{N+1}$ over $\mathcal M$.
By \cref{lem:normalization}, the fixed-step method \ITEMwf$(w)$ attains that bound at general $L$.
For $d\ge N+2$, \cref{cor:advance} gives the nonzero subdiagonal entries required for the certificate in \cref{lem:common-cert}.
\Cref{lem:wf-certificate} determines that certificate for every optimal fixed-step method.
At $q=0$, \eqref{eq:certgap-common-wf} determines $\Gamma$ independently of the output row, and the certificate determines $S$.
Since $\lambda_{i-1,i}+\lambda_{\star,i}=\alpha_i>0$ for $1\le i\le N$, \cref{lem:coefficient-balances}(c) determines every row of $J=C$, including the output row.

Write $\Delta_i=A_{i+1}-A_i$.
Here $P_i=r^2=2w_x/A_{N+1}$, and as in the proof of \cref{lem:wf-scalars}, $b_i=1$ and $\ell_i=\Delta_i/(2w_x)$.
With $J=C$, \eqref{eq:wf-rows} gives $\alpha_iC_{i,j}=\beta_j-(1-\alpha_i)\omega_j$.
Using $\beta_j-(1-\alpha_j)\omega_j=\alpha_j$ and $\omega_j=\Delta_j/(2w_x)$ gives
\begin{equation}\label{eq:convex-wf-coefficients}
 C_{i,j}=\frac{A_{j+1} + (\Delta_j / 2w_x) (A_{i+1}-A_{j+1})}{A_{i+1}}
 \qquad(0\le j<i\le N).
\end{equation}

At $w=(1,0,0)$, \eqref{eq:itemwf-convex-sequence} gives $A_i=4\theta_{i-1}^2$ for $1\le i\le N$ and $A_{N+1}=2\theta_N^2$, where
\begin{equation*}
 \theta_0=1,\qquad \theta_i^2-\theta_i=\theta_{i-1}^2\quad(1\le i<N),
 \qquad \theta_N^2-\theta_N=2\theta_{N-1}^2 .
\end{equation*}
These are the \OGM parameters, and its guarantee at $L=1$ is $1/(2\theta_N^2)$ \citep{kimOptimizedFirstorderMethods2016}.
Since it attains the same bound, uniqueness at $d\ge N+2$ identifies its dimension-independent array with \ITEMwf$(1,0,0)$.
\end{proof}

We now determine the minimax values for the distance criterion and for the function-value criterion with zero initial distance weight.

\begin{proposition}[Minimax values at $\mu=0$]\label{cv:prop:five}
Suppose $\mu=0$, $L>0$, and $d\ge1$.
With $1/0=+\infty$, the fixed-step distance minimax value is $1/w_x$ for every weight.
For $w_x>0$, this value also equals $\inf_{M\in\mathcal M}\E_w^x(M)$.
The fixed-step function-value minimax value for $w_x=0$ is $L/(2w_f)$.
Every finite value here is attained by gradient descent with any constant step size $\eta\in(0,2/L)$, so the optimal arrays are nonunique.
If the value is infinite, every fixed-step method has infinite worst-case ratio.
\end{proposition}
\begin{proof}
By \cref{lem:normalization} we work at $L=1$.
Consider a fixed-step method $C$, a nonzero starting point, and $f_t(x)=t\norm{x}^2/2$ for $0<t\le1$.
Its iterates are $x_i=p_i(t)x_0$, where $p_0=1$ and $p_i(t)=1-t\sum_{j<i}C_{i,j}p_j(t)$.
Thus each $p_i$ is a polynomial with $p_i(0)=1$.
The distance and function-value ratios on these instances are
\begin{equation*}
 \frac{p_N(t)^2}{w_x+w_ft+w_gt^2},
 \qquad
 \frac{t p_N(t)^2}{2(w_x+w_ft+w_gt^2)} .
\end{equation*}
As $t\downarrow0$, the first tends to $1/w_x$, and the second tends to $1/(2w_f)$ when $w_x=0$.
This gives the fixed-step lower bounds, including the infinite cases.

For gradient descent, $x_{i+1}=x_i-\eta g_i$.
Smoothness gives $f_{i+1}\le f_i-\eta(2-\eta)\norm{g_i}^2/2$.
At $q=0$, adding $\islack_{\star,i}$ and $\islack_{i,\star}$ in \eqref{eq:residual} also gives $\ip{g_i}{x_i-x_\star}\ge\norm{g_i}^2$, so
$\norm{x_{i+1}-x_\star}^2\le\norm{x_i-x_\star}^2-\eta(2-\eta)\norm{g_i}^2$.
Both errors are therefore nonincreasing.
Using $D_w\ge w_x\norm{\Delta x}^2$ and $D_w\ge2w_f(f_0-f_\star)$ gives the finite upper bounds.
For general $L$, the cumulative array has $C_{i,j}=L\eta$ for $j<i$, so distinct step sizes give distinct arrays.
For $w_x>0$, the lower bound $1/w_x$ also holds over $\mathcal M$.
Indeed, for $f\equiv0$ and $x_0\ne x_\star$, every such method returns $x_N=x_0$, and $D_w=w_x\norm{\Delta x}^2$.
\end{proof}

\begin{remark}[Where the argument for $0<q<1$ uses $q>0$]\label{rem:convex-steps}
By \cref{cv:prop:five}, no criterion considered there has a uniquely optimal fixed-step method at $\mu=0$, so no argument can determine the method for these criteria.
For $\E_w^f$ with $w_x>0$, each use of $q>0$ in the proof of \cref{lem:wf-certificate} has a substitute at $q=0$: the output term in \eqref{eq:certgap-common-wf} vanishes, and the recurrence in \cref{lem:coefficient-balances}(c) through $i=N$ determines the output row without the terminal identity $x_N=\bar x_N$ of \cref{cor:terminal}.
For the criteria of \cref{cv:prop:five}, some steps have no substitute.
For $\E_w^x$, every edge leaving $\idxset_{\le i}$ in the proof of \cref{lem:distance-cut} has slack $-q/(1-q)$, which vanishes at $q=0$, so the certificate identity no longer determines the sum of their multipliers.
For $\E_w^f$ with $w_x=0$, the proof of \cref{lem:wf-star} derives $n=0$ from $q(1-q)\norm n^2\le0$, and the parameters of \cref{def:certificate-parameters-wf} degenerate, since $q=0$ and $w_x=0$ give $r=0$.
\end{remark}

\end{document}